\documentclass[psamsfonts]{amsart}

\usepackage[utf8]{inputenc}
\usepackage[T1]{fontenc}
\usepackage[english]{babel}
\usepackage{amsmath,amssymb,amsthm}

\usepackage{mathtools}
\usepackage{microtype}
\usepackage{graphicx}
\usepackage{enumitem}
\usepackage{tikz-cd}
\usepackage{aliascnt}
\usepackage{hyperref}
\usepackage[all]{hypcap}
\usepackage[english,nameinlink,noabbrev]{cleveref}
\usepackage[dvipsnames]{xcolor}
\usepackage{cancel}
\usepackage[normalem]{ulem}

\hypersetup{hidelinks,pdftitle={Homotopical lower bounds on the entropy of attractors},pdfauthor={Natalia Averna, Héctor Barge, AND J.J. Sánchez-Gabites}}
\setlist[enumerate,1]{label=\textup{(\roman*)},leftmargin=*,itemsep=0.3em}
\setlist[itemize]{leftmargin=*,itemsep=0.3em}
\numberwithin{equation}{section}

\theoremstyle{plain}
\newtheorem{teorema}{Theorem}[section]

\newaliascnt{lema}{teorema}
\newtheorem{lema}[lema]{Lemma}
\aliascntresetthe{lema}

\newaliascnt{proposicion}{teorema}
\newtheorem{proposicion}[proposicion]{Proposition}
\aliascntresetthe{proposicion}

\newaliascnt{corolario}{teorema}
\newtheorem{corolario}[corolario]{Corollary}
\aliascntresetthe{corolario}

\theoremstyle{definition}
\newaliascnt{definicion}{teorema}
\newtheorem{definicion}[definicion]{Definition}
\aliascntresetthe{definicion}

\newaliascnt{ejemplo}{teorema}
\newtheorem{ejemplo}[ejemplo]{Example}
\aliascntresetthe{ejemplo}

\theoremstyle{remark}
\newaliascnt{observacion}{teorema}
\newtheorem{observacion}[observacion]{Remark}
\aliascntresetthe{observacion}

\crefname{teorema}{theorem}{theorems}
\Crefname{teorema}{Theorem}{Theorems}
\crefname{lema}{lemma}{lemmas}
\Crefname{lema}{Lemma}{Lemmas}
\crefname{proposicion}{proposition}{propositions}
\Crefname{proposicion}{Proposition}{Propositions}
\crefname{corolario}{corollary}{corollaries}
\Crefname{corolario}{Corollary}{Corollaries}
\crefname{definicion}{definition}{definitions}
\Crefname{definicion}{Definition}{Definitions}
\crefname{ejemplo}{example}{examples}
\Crefname{ejemplo}{Example}{Examples}
\crefname{observacion}{remark}{remarks}
\Crefname{observacion}{Remark}{Remarks}

\newcommand{\Z}{\mathbb{Z}}
\newcommand{\Q}{\mathbb{Q}}
\newcommand{\R}{\mathbb{R}}

\newcommand{\Int}{\operatorname{int}}
\newcommand{\htop}{h_{\mathrm{top}}}

\newcommand{\NW}{\mathsf{NW}}

\DeclareMathOperator{\dist}{dist}

\definecolor{figPurple}{HTML}{00728A}
\definecolor{figGreen}{HTML}{C78300}
\definecolor{figRed}{HTML}{171717}
\definecolor{figDarkRed}{HTML}{171717}
\colorlet{figGray}{figPurple!70!white}
\definecolor{figTienda}{HTML}{E63946}

\title[{Homotopical lower bounds on the entropy of attractors}]{Homotopical lower bounds on the entropy of attractors}

\author{Natalia Averna}
\address{Facultad de Ciencias Matem\'aticas, Universidad Complutense de Madrid, 28040 Madrid, Espa\~na}
\curraddr{}
\email{naverna@ucm.es}

\author{H\'ector Barge}
\address{E.T.S. Ingenieros Inform\'aticos, Universidad Polit\'ecnica de Madrid, 28660 Madrid, Espa\~na}
\curraddr{}
\email{h.barge@upm.es}
\thanks{The authors are partially supported by the Spanish Ministerio de Ciencia e Innovaci\'on grant PID2024-156663NB-I00 funded by MICIU/AEI/10.13039/501100011033 (Ministerio de Ciencia,
 Innovación y Universidades and Agencia Estatal de Investigación, Spain), the first author is also supported by a UCM--Santander predoctoral contract (CT22/25) and the second author is also supported by grant PID2025-174633NA-I00 funded by MICIU/AEI/10.13039/501100011033 (Ministerio de Ciencia,
Innovación y Universidades and Agencia Estatal de Investigación, Spain)}

\author{J.J. S\'anchez-Gabites}
\address{Facultad de Ciencias Matem\'aticas, Universidad Complutense de Madrid, 28040 Madrid, Espa\~na}
\curraddr{}
\email{jajsanch@ucm.es}

\date{}

\begin{document}
\thispagestyle{firstpage}

\begin{abstract}
In this paper, we explore the interactions between the topological and dynamical complexities of attractors of homeomorphisms in manifolds. We see that if $K$ is an attractor of a homeomorphism $f$, the entropy of $f|_K$ is bounded below by $(\log m)/r$ where $m$ and $r$ are numbers that depend only on the homotopy type of the attractor. As a consequence of this result, we exhibit examples of attractors whose topology forces positive topological entropy, such as the dyadic solenoid.
\end{abstract}

\maketitle

\section{Introduction}

Consider a discrete dynamical system generated by iterating a homeomorphism $f$ of a manifold $M$. If a compact set $P$ is carried by $f$ into its interior, then $K = \bigcap_{n \geq 0} f^n(P)$ is called an attractor (more precisely, a Lyapunov stable attractor). Attractors play a very prominent role in dynamics because they capture (part of) the long-term behaviour of a system.

The topology and dynamics of an attractor $K$ are often very complicated, and in this paper we explore a certain aspect of the interaction between the two types of complexity. As a quantitative measure of dynamical complexity we take the topological entropy of $f|_K$. We will prove the following: if $K$ is an attractor for a homeomorphism $f$, then the entropy of $f|_K$ is bounded below by the expression $(\log m)/r$, where $m$ and $r$ are certain numbers that depend only on the homotopy type of the attractor $K$. We emphasize that the interest of this result lies in the fact that $m$ and $r$ depend only on the topological space $K$ ``in the abstract'' and not on how $K$ is embedded or what the homeomorphism $f$ is. 

Before moving ahead we say a few general words about \v{C}ech cohomology, since it will play a central role in this paper. When dealing with a complicated compactum $K$ it is often the case that it does not contain enough singular chains to probe its topology. In that case its singular (i.e. ``ordinary'') homology and cohomology provide little information about it. By contrast, \v{C}ech's theory allows chains with small discontinuities and therefore is better at capturing the topology even in the presence of local irregularities. A good example is provided by the standard dyadic solenoid. Its path connected components are just arcs. Since any singular chain must be contained in such a component, the dyadic solenoid has the singular (co)homology of a point. However, its \v{C}ech (co)homology is different from that of a point. In fact, $\check{H}^1(K;\mathbb{Q}) \cong \mathbb{Q}$ and $\check{H}^1(K;\mathbb{Z})$ is (isomorphic to) the dyadic rationals $\{m/2^n : m,n \in \mathbb{Z}\} \subseteq \mathbb{Q}$.

To each abelian group $G$ we will associate a set of prime numbers called the denominators of $G$. Their definition (\Cref{sec:3}) is based on the notion of $p$-independence in an abelian group. With this notion at hand we can state the main theorem as follows:
\medskip

{\it Theorem.} Let $K$ be an attractor of a homeomorphism $f$ of a smooth manifold. Then the entropy of $f|_K$ is bounded below by $(\log m)/r$, where $m$ is the product of the denominators of $\check{H}^1(K;\mathbb{Z})$ and $r$ is the dimension of $\check{H}^1(K;\mathbb{Q})$. Both $m,r$ are finite.
\medskip

If $f$ is not just a homeomorphism but a $\mathcal{C}^{\infty}$ diffeomorphism, then the same results hold true replacing $\check{H}^1(K;\mathbb{Z})$ and $\check{H}^1(K;\mathbb{Q})$ with their analogues in any degree $q$.

\v{C}ech cohomology is a topological invariant, and even a homotopy invariant. Thus, so are the numbers $m$ and $r$. Hence, the bound $(\log m)/r$ depends only on the homotopy type of the compact set $K$ itself and applies, e.g., to all its realizations as an attractor of a homeomorphism of a smooth manifold, regardless of the embedding and the details of the dynamics. This ``universality across embeddings and dynamics'' distinguishes our results from the earlier ones in \cite{MontealegreSanchezGabites}. The bound obtained there is also ``universal across $\mathcal{C}^{\infty}$ dynamics'' but applies only to a certain family of attractors in $\mathbb{R}^3$ and depends in an essential way on how they are embedded in ambient space. In exchange for this loss of generality, the geometric methods used there capture information about the embedding that cohomology may fail to detect (see \Cref{ej:whitehead}) and can provide, in that particular framework, sharper bounds than the ones obtained here.

A straightforward application of our main theorem will show that any attractor with the homotopy type of an $n$-adic solenoid must have an entropy at least $\log (p_1 \cdot \ldots \cdot p_s)$, where the $p_i$ are the prime divisors of $n$.
This example, however, does not reflect the algebraic subtleties involved in the bound $(\log m)/r$. The reason is that for a solenoid $\check{H}^1(K;\mathbb{Z})$ has a rational rank one, and for such groups the denominators are just the primes $p$ such that every element is infinitely divisible by $p$. When $\check{H}^1(K;\mathbb{Z})$ has a rational rank greater than one, infinite divisibility is no longer the right notion and the appropriate invariant turns out to be the set of denominators mentioned above. In \Cref{sec:6} we discuss Williams $1$-solenoids, which provide a good illustration of this.

The paper is structured as follows. In \Cref{sec:2} we recall the definitions of topological entropy and (Lyapunov stable) attractor. We also recall the results by Manning and Yomdin that allow us to establish homological lower bounds of entropy. \Cref{sec:3}  deals with denominators of abelian groups, including its definition, examples, and a useful characterization for torsion free abelian groups. In \Cref{sec:denominadores} we focus on the computation of the denominators of groups that are direct limits of a given finitely generated abelian group with a single bonding endomorphism. \Cref{sec:5} contains the proofs of the main results of the paper. In \Cref{sec:6} we present a family of Williams Solenoids that can only be realized as attractors of homeomorphisms with positive entropy. In \Cref{sec:7} we discuss the role of invertibility in the obtained results and relate them with a classical result from continuum theory.

\section{Some background information}\label{sec:2}

We assume that the reader is familiar with the basic notions and results about homology theory and dynamical systems. Here we limit ourselves to a brief reminder of some ideas and results that will be needed in the paper. Details can be found in \cite{katokhasselblatt} (for dynamics) and \cite{munkres} (for homology theory).

\subsection{Entropy} Let $g\colon X \to X$ be a continuous map of a compact metric space $X$. Fix a small $\epsilon > 0$ and a large time-length $n$. One then finds the smallest number $N(n,\epsilon)$ of initial conditions $\{x\}$ that are representative of the dynamics at a scale $\epsilon$ and up to time $n$. By this we mean that for every $y \in X$ there is an $x$ such that the distance between $g^k(x),g^k(y)$ is smaller than $\epsilon$ for all $k = 0,1,\ldots, n$. In general the naive expectation is that $N(n,\epsilon)$ grows exponentially in $n$, so one extracts its exponential growth rate as $\limsup_{n \rightarrow +\infty} (\log N(n,\epsilon))/n$. Then taking the limit as $\epsilon \rightarrow 0$ gives the topological entropy $\htop(g)$. 

Suppose now that $X$ is a compact manifold (possibly with boundary). We consider the induced homomorphisms $g_{*,q}\colon H_q(X;\mathbb{R}) \to H_q(X;\mathbb{R})$. These homology groups are finite-dimensional vector spaces. The celebrated theorems of Manning and Yomdin provide lower bounds on the entropy of $g$ as follows:

\begin{teorema}[Manning, {\cite[Theorems 1 and 2]{Manning1975}}]
\label{thm:manning} We have $\htop(g)\geq\log|\lambda|$ for every nonzero complex eigenvalue $\lambda$ of the induced homomorphism $g_{*,1}$.
\end{teorema}

\begin{teorema}[Yomdin, {\cite{yomdin}}]
\label{thm:yomdin} Assume $X$ and $g$ are both $\mathcal{C}^{\infty}$. Then $\htop(g)\geq \log|\lambda|$ for every nonzero complex eigenvalue $\lambda$ of any of the induced homomorphisms $g_{*,q}$.
\end{teorema}

For the purposes of this paper it is best to reformulate both bounds in terms of cohomology. This is immediate. With coefficients in a field cohomology is always dual to homology: $H^q(X;\mathbb{R}) \cong {\rm Hom}(H_q(X;\mathbb{R}), \mathbb{R})$ and the map $g^*_q$ is the dual of $g_{*,q}$. Since all the groups (actually, real vector spaces) involved are finitely generated because $X$ is a compact manifold, the eigenvalues of $g^*_q$ and $g_{*,q}$ are the same. In the sequel we just use the cohomological version and omit the indices $q$.

\subsection{Attractors} Let $f\colon M \to M$ be a homeomorphism of a manifold $M$. A trapping region is a compact set $P$ that satisfies $f(P) \subseteq \Int P$. The attractor determined by $P$ is $K \coloneqq \bigcap_{n \geq 0} f^n(P)$. The set $K$ is compact and invariant. Its basin of attraction is
\[
\mathcal{A}(K)=\left\{x\in M:\lim_{n\to\infty}\dist(f^n(x),K)=0\right\}.
\]
One easily shows that $\mathcal{A}(K) = \bigcup_{k \geq 0} f^{-k}(\Int P)$. Hence for every compact subset $C$ of $\mathcal{A}(K)$ there exists $k$ such that $C \subseteq f^{-k}(P)$. This implies that ${\rm dist}(f^n(C),K) \rightarrow 0$ as $n \rightarrow +\infty$. Hence $K$ attracts not only points, but arbitrary compacta of $\mathcal{A}(K)$.

Recall that a point $x$ is called wandering if it has a neighbourhood $U$ such that $f^n(U) \cap U = \varnothing$ for every $n \geq 1$. We claim that every point $x \in \mathcal{A}(K) \setminus K$ is wandering. Let $C \subseteq \mathcal{A}(K) \setminus K$ be a compact neighbourhood of $x$ and $V$ a neighbourhood of $K$ disjoint from $C$. There exists $n_0$ such that $f^n(C) \subseteq V$ for every $n \geq n_0$, so those iterates of $C$ are disjoint from $C$. Also, since $x \not\in K$ and it is attracted by $K$, it cannot be periodic. Hence $x,f(x), \ldots$ are all different points and by reducing $C$ one can achieve that $C, f(C), f^2(C), \ldots, f^{n_0-1}(C)$ also be disjoint. Thus $x$ is wandering.

\begin{lema} \label{lem:no-errante} Let $P$ be a trapping region and $K$ the attractor it determines. Then $h_{\rm top}(f|_K) = h_{\rm top}(f|_P)$.
\end{lema}
\begin{proof} We consider the restricted dynamical system $f|_P\colon P \to P$ and denote by $\NW(f|_P)$ its set of non-wandering points. The inequality $h_{\rm top}(f|_K) \leq h_{\rm top}(f|_P)$ is obvious since $K$ is an invariant subset of $P$. For the reverse one, the paragraph above shows that $\NW(f|_P) \subseteq K$. It is well known that the entropy is carried by the non-wandering set \cite[Proposition 2.52]{Bruin2023}, so $h_{\rm top}(f|_P) = h_{\rm top}(f|_{\NW(f|_P)}) \leq h_{\rm top}(f|_K)$. 
\end{proof}

Now we discuss a technical point. Let again $P$ be a trapping region and $K$ the attractor it determines. For later arguments we will need $P$ to have a finitely generated cohomology $H^*(P;\mathbb{Z})$. We do not know if such a $P$ exists in general (i.e. when $M$ is an arbitrary topological manifold), but it certainly does when $M$ is smooth ($\mathcal{C}^1$) or triangulable, which covers virtually all the manifolds $M$ that one may come across in dynamics.

Let us prove this when $M$ is a smooth manifold, for example. One takes a differentiable map $\theta\colon M \to [0,1]$ such that $\theta(f(P)) = 0$ and $\theta(M \setminus \Int P) = 1$. Let $P' \coloneqq \theta^{-1}([0,c])$ where $0<c<1$ is a regular value of $\theta$ and $\theta|_{\partial M}$ (should $M$ have a boundary). Then $P'$ is a compact manifold, and it clearly satisfies $f(P') \subseteq \Int P'$. It follows from these that $P'$ is still a trapping region and the attractor it determines is again $K$. In the sequel we will freely take trapping regions that are compact manifolds without further explanation.

\section{Denominators of an abelian group}\label{sec:3}

Let $G$ be an abelian group. Whenever we write a linear combination of the form $\sum k_i x_i$ it is understood that the sum is finite, the $k_i$ are integers and the $x_i$ are elements from $G$. Recall that elements $x_1, \ldots, x_r \in G$ are \emph{$\Z$-independent} if $\sum k_i x_i$ vanishes only when all the $k_i$ are zero. The rational rank of $G$ is the largest number $r$ of $\Z$-independent elements. In our dynamical setting only groups $G$ with a finite rational rank will arise. We remark that this does not mean that $G$ is finitely generated; e.g. the group of dyadic rationals $\{m/2^n : m,n \in \mathbb{Z}\}$ has a rational rank $1$ but is not finitely generated. 

The following definition is taken from \cite[Chapter~V]{Fuchs1970}.

\begin{definicion} \label{def:p-indep} Let $G$ be an abelian group and $p$ a prime number. We say that the elements $x_1, \ldots, x_r \in G$ are \emph{$p$-independent} if the following holds: $\sum k_i x_i$ lies in $p^mG$ only when $p^m$ divides the coefficients $k_i$ of all the nonzero summands $k_i x_i \neq 0$.
\end{definicion}

\begin{definicion} Let $G$ be an abelian group of a finite rational rank $r$. A prime number $p$ is a \emph{denominator of $G$} if no family of $r$ elements $x_1, \ldots, x_r \in G$ that is $\Z$-independent is also $p$-independent.
\end{definicion}

\begin{ejemplo} \label{ej:p-adicos} Suppose $G$ has a nontorsion element $x$ that is infinitely divisible by $p$ in the following sense: for each $m = 1,2,\ldots$ there exists $y_m \in G$ such that $x = p^m y_m$. Then $p$ is a denominator of $G$.

Let $r$ be the rational rank of $G$ and take any $\Z$-independent family $x_1, \ldots, x_r \in G$. There exists a linear combination $ax+\sum_{i=1}^r k_i x_i=0$, and some $k_i$ must be nonzero since otherwise $x$ would be a torsion element. We take $m$ larger than the largest power of $p$ contained in all the nonzero $k_i$. Then $\sum_{i=1}^r k_i x_i=-ax\in p^{m+1}G$, but some nonzero $k_i$ is not divisible by $p^{m+1}$. Hence $p$ is a denominator of $G$.

\end{ejemplo}

The following criterion will be useful:

\begin{lema} \label{lem:denominadores-equivalencia} Let $G$ be a torsion-free abelian group of finite rational rank $r$. The quotient $G/pG$ has an obvious structure of $\mathbb{F}_p$-vector space. A prime number $p$ is a denominator of $G$ if and only if $\dim_{\mathbb{F}_p}(G/pG) < r$.
\end{lema}
\begin{proof} Suppose first that $p$ is a denominator. We prove that any $r$ elements $x_1 + pG, \ldots, x_r + pG$ in $G/pG$ are linearly dependent. We need to distinguish two cases.

(i) If the $x_i$ are $\Z$-dependent, there is a linear combination $\sum k_i x_i = 0$ where not all the $k_i$ are zero. We extract the largest power $p^{\ell}$ that divides all the $k_i$, set $k'_i \coloneqq k_i /p^{\ell}$, and write $p^{\ell} \sum k'_i x_i = 0$. Since $G$ has no torsion, $\sum k'_i x_i = 0$ where at least one of the $k'_i$ is not divisible by $p$. Viewed in the vector space $G/pG$, this gives a linear combination of $x_i + pG$ that is zero without all of its coefficients being zero.

(ii) Now suppose the $x_i$ are $\Z$-independent. By the definition  of denominator there exists a linear combination $\sum k_i x_i = p^m y $ such that $p^m$ does not divide all the $k_i$ for which $k_i x_i \neq 0$. Since $G$ is torsion free, this is equivalent to saying that $p^m$ does not divide all the $k_i$. Let $p^{\ell}$ be the largest power of $p$ that divides all the $k_i$, so that $\ell < m$, and rewrite the above as $p^{\ell} (\sum k'_i x_i - p^{m- \ell}y) = 0$. Since $G$ is torsion free, $\sum k'_i x_i = p^{m-\ell}y$. Notice that $p$ does not divide all the $k'_i$ by the choice of $\ell$, so passing to $G/pG$ we see that $\sum k'_i (x_i + pG) = pG$ is a null combination whose coefficients are not all zero.

For the converse, let $x_1, \ldots, x_r \in G$ be $\Z$-independent. In the quotient $G/pG$ there must exist a null linear combination of these with nonzero coefficients. Thus there exist integers $k_i$ not all divisible by $p$ and such that $\sum k_i x_i \in pG$. Therefore the $x_i$ are not $p$-independent and so $p$ is a denominator of $G$.
\end{proof}

\begin{corolario}
   If $G$ is a torsion free abelian group of rational rank $1$, then $p$ is a denominator of $G$ if and only if every element of $G$ is divisible by $p$.  
\end{corolario}
    
We conclude with a comment on the relation between denominators and torsion. Let $G$ be an abelian group and $x_1, \ldots, x_r \in G$  $p$-independent. Suppose that $\sum k_i x_i$ lies in $p^mG$ modulo a torsion element $z$; say $\sum k_i x_i = p^m y + z$. Multiplying by an appropriate $t \neq 0$ such that $tz = 0$ gives $\sum (tk_i)x_i = p^m ty$. If $p^{\ell}$ is the largest power of $p$ that divides $t$ we see that $\sum (tk_i)x_i \in p^{m+\ell}G$. Then $p^{m+\ell}$ must divide all $tk_i$ and therefore $p^m$ must divide all the $k_i$. A similar argument works for $\Z$-independence. This implies immediately the following:

\begin{lema} \label{lem:quita_torsion} Let $G$ have a finite rational rank. Let $T$ be the torsion subgroup of $G$. Then $G/T$ has the same rational rank as $G$, and $p$ is a denominator of $G$ if and only if it is a denominator of $G/T$.
\end{lema}

\section{Denominators of direct limits} \label{sec:denominadores}

This section contains algebraic machinery that will be key to the proof of our main theorem.

Let $G$ be an abelian group and let $\varphi\colon G\to G$ be an endomorphism. We will consider the direct system
\[
G\xlongrightarrow{\varphi}G\xlongrightarrow{\varphi}G\xlongrightarrow{\varphi}\cdots
\]
and denote its direct limit by $G^* \coloneqq \varinjlim(G,\varphi)$. Recall that this abelian group is constructed as a quotient of the direct sum $\bigoplus_{n\geq0}G$ by identifying each $x$ in the $n$th copy of $G$ with the element $\varphi(x)$ in the $(n+1)$th copy of $G$, then with $\varphi^2(x)$ in the $(n+2)$th copy, etc. We will denote by $[x,n] \in G^*$ the class of an element $x$ in the $n$th copy of $G$. Thus we have
\[
[x,n]=[y,m]\quad\Longleftrightarrow\quad\text{there exists }\ell\geq n,m\text{ such that }\varphi^{\ell-n}(x)=\varphi^{\ell-m}(y).
\]

Every element of the direct limit has a representative of the form $[x,n]$, since any finite sum $\sum k_i [x_i,n_i]$ can be pushed down the sequence to a common stage:
\[
\sum k_i [x_i,n_i]=\sum k_i[\varphi^{N-n_i}(x_i),N],\quad N\geq n_1,\dots,n_k.
\]

For later use we record the following remarks, whose proof is an easy exercise:

\begin{observacion} \label{obs:finitos} (1) Suppose $G$ is finite. Then $G^*$ has at most $|G|$ elements, and the equality holds precisely when $\varphi$ is a bijection.

(2) Suppose $\varphi$ is injective. Then $G^*$ is finitely generated if and only if $\varphi$ is an isomorphism and $G$ is finitely generated.
\end{observacion} 

Related questions for stationary torsion-free groups such as $G^*$ have been studied from a $p$-adic point of view in the preprint \cite{Maloney2016}, of which we became aware after this work was completed. We present here an elementary, self-contained treatment tailored to our setting, which also covers non-injective endomorphisms and groups with torsion. In particular, the goal in this section is to compute the denominators of $G^*$. Before doing that, we start with an example of a group that has $2$ as a denominator but no element infinitely divisible by $2$, exhibiting that having elements infinitely divisible by some prime $p$ is not a necessary condition for $p$ to be a denominator despite being sufficient as seen in \Cref{ej:p-adicos}.

\begin{ejemplo}\label{ej:infino}
Consider
\[
G=\varinjlim(\Z^2,A),
\qquad
A=\begin{pmatrix}2&2\\2&1\end{pmatrix}.
\]
Since $A$ is injective, the maps $v\mapsto[v,n]$ identify each stage with a subgroup of $G$. These subgroups form an increasing sequence whose union is $G$, so $G$ is torsion-free and has rational rank $2$.

To see that $2$ is a denominator, represent any two elements at a common stage as $[v_1,n]$ and $[v_2,n]$. Both $Av_1$ and $Av_2$ have even first coordinate. Thus we can choose $c_1,c_2\in\{0,1\}$, not both zero, such that $c_1Av_1+c_2Av_2=2w$ for some $w\in\Z^2$. Consequently,
\[
c_1[v_1,n]+c_2[v_2,n]=2[w,n+1],
\]
so every $\Z$-independent pair is $2$-dependent.

Suppose now that $[v,n]\neq0$, with $v=(a,b)$, is infinitely divisible by $2$. The endomorphism $[v,n]\mapsto[Av,n]$ preserves this property, and so do integer linear combinations. Hence
\[
a[Av,n]-(2a+2b)[v,n]=[(0,c),n],
\qquad c=2a^2-ab-2b^2,
\]
is also infinitely divisible by $2$. Moreover, $c\neq0$: if $b=0$, this is immediate; otherwise, $c=0$ would imply $a/b=(1\pm\sqrt{17})/4$, which is irrational.

Write $c=2^t d$ with $d$ odd. By infinite divisibility, there exists $[w,m]$ such that
\[
2^{t+1}[w,m]=2^t[(0,d),n].
\]
Cancelling $2^t$, since $G$ is torsion-free, and taking $m\geq n$, injectivity of the stage maps gives
\[
2w=A^{m-n}(0,d).
\]
This is impossible: the second coordinate of $(0,d)$ is odd, and $A(u,v)=(2u+2v,2u+v)$ preserves this parity. Thus no nonzero element of $G$ is infinitely divisible by $2$.
\end{ejemplo}

Now we introduce some more definitions that we need in order to compute the denominators of $G^*$.

Let $T$ denote the torsion subgroup of $G$ and observe that $\varphi(T) \subseteq T$. This implies that $J \coloneqq \bigcup_{n \geq 0} \varphi^{-n}(T)$ is a subgroup of $G$. We check that the quotient $G/J$ is torsion-free. If $x+J \in G/J$ is annihilated by some nonzero integer $a$, then $ax \in J$ and so there exist a nonzero integer $b$ and an iterate $j \geq 0$ such that $b \varphi^j(ax) = 0$. Then $\varphi^j(x)$ is annihilated by the nonzero integer $ab$, so $x \in J$ and $x+J$ was zero to begin with.

Clearly $\varphi(J) \subseteq J$, and so $\varphi$ descends to an injective endomorphism $\beta$ of $G/J$. Now suppose $G$ is finitely generated. Then so is $G/J$, so it is a free group because it is torsion free. Hence $\beta$ has a well defined determinant $\det(\beta)$ that is nonzero. (If $G/J = 0$ we declare the determinant of $\beta$ to be $+1$). The main theorem in this section is the following:

\begin{teorema} \label{teo:algebra} Let $G$ be a finitely generated abelian group. Let $\varphi\colon G \to G$ be an endomorphism and define $G^* = \varinjlim (G,\varphi)$ as before. Then the rational rank of $G^*$ equals the rank of the free group $G/J$, and a prime number $p$ is a denominator of $G^*$ if and only if $p$ divides $\det(\beta)$. In particular, $G^*$ has finitely many denominators.    
\end{teorema}

We are going to prove the theorem first in a simple case:
\begin{lema}
\label{lem:denominadores-inyectivo}
Suppose $G$ is a finitely generated free group of rational rank $r$. Assume  $\varphi\colon G\to G$ is injective. Then the group $G^*=\varinjlim(G,\varphi)$ is torsion-free and has rational rank $r$. Moreover, a prime number $p$ is a denominator of $G^*$ if and only if it divides $\det(\varphi)$.
\end{lema}

Notice that in this case $J = \{0\}$ because $\varphi$ is injective and $G$ has no torsion, and so $\beta = \varphi$. Thus this is indeed a particular case of the general theorem.

\begin{proof} Any linear combination of elements in $G^*$ can be represented as $\sum k_i [x_i,n]$ in a common stage $n$. This equals $[\sum k_ix_i, n]$ and, since $\varphi$ is injective, it is zero in $G^*$ if and only if $\sum k_i x_i = 0$ in $G$. It follows that $G$ and $G^*$ have the same rational rank. The same argument shows that $G^*$ does not have torsion elements.

Fix a prime $p$. It is easy to check that any basis $x_1, \ldots, x_r$ of $G$ (as a free abelian group) gives a basis $x_1 + pG, \ldots, x_r + pG$ for $G/pG$ as an $\mathbb{F}_p$-vector space. Thus $G/pG$ has dimension $r$. Now consider the endomorphism
\[
\varphi_p\colon G/pG\longrightarrow G/pG,\qquad \varphi_p(x+pG)=\varphi(x)+pG
\]
induced by $\varphi$ in the quotient $G/pG$. The projection $G\to G/pG$ induces a surjective homomorphism
\[
\Phi\colon G^*\longrightarrow\varinjlim(G/pG,\varphi_p),\qquad \Phi([x,n])=[x+pG,n].
\]

If $[x,n]\in\ker\Phi$, there exists $j\geq0$ such that
\[
\varphi_p^j(x+pG)=0.
\]
This means that $\varphi^j(x)\in pG$. Writing $\varphi^j(x)=py$ for some $y\in G$, we obtain
\[
[x,n]=[\varphi^j(x),n+j]=p[y,n+j]\in pG^*.
\]
Conversely, every element of $pG^*$ has the form $p[y,m]=[py,m]$, whose image under $\Phi$ is zero. Thus, $\ker\Phi=pG^*$ and so $\Phi$ provides an isomorphism 
\[
G^*/pG^*\cong\varinjlim(G/pG,\varphi_p).
\]

Recall that $G^*$ is torsion-free and has a rational rank $r$. Thus by \Cref{lem:denominadores-equivalencia}, $p$ is a denominator of $G^*$ if and only if $\dim_{\mathbb{F}_p}(G^*/pG^*) < r$ or, equivalently, $G^*/pG^*$ has less than $pr$ elements. Since $G/pG$ has dimension $r$, it has $pr$ elements. By \Cref{obs:finitos}.(1) the direct limit $\varinjlim (G/pG,\varphi_p)$ and hence also $G^*$ have less than $pr$ elements precisely when $\varphi_p$ is not a bijection; i.e. precisely when $p$ divides $\det(\varphi)$.
\end{proof}

We can finally prove \Cref{teo:algebra} very easily:

\begin{proof}[Proof of \Cref{teo:algebra}] The group $G/J$ is finitely generated, because it is a quotient of $G$, and is torsion free so it is free of finite rank. Also, $\beta$ is injective because $\varphi^{-1}(J) \subseteq J$. Hence by \Cref{lem:denominadores-inyectivo}, applied to $G/J$ and $\beta$, we have that the denominators of $\varinjlim (G/J,\beta)$ are precisely the prime divisors of $\det(\beta)$.

Consider the surjective homomorphism $\Phi\colon G^* \to \varinjlim (G/J,\beta)$ defined by $[x,n] \mapsto [x+J,n]$. Since $\beta$ is injective, an element $[x,n] \in G^*$ goes to zero via $\Phi$ if and only if $x$ goes to zero in $G/J$; i.e. if and only $x \in J$. Notice that an element $[x,n] \in G^*$ is a torsion element if and only if there exists a nonzero integer $k$ such that $k[x,n] = 0$, which means that $\varphi^j(kx) = k\varphi^j(x)= 0$ for some $j \geq 0$. In other words, $[x,n]$ is a torsion element if and only if $x \in J$. Therefore $\ker \Phi$ is exactly the torsion subgroup $T^*$ of $G^*$, and so $G^*/T^* \cong \varinjlim (G/J,\beta)$.

By \Cref{lem:quita_torsion} the denominators of $G^*$ are those of $G^*/T^*$. The theorem then follows from the preceding two paragraphs.
\end{proof}

\begin{corolario}
\label{cor:generacion-denominadores}
With the notation and assumptions of \Cref{teo:algebra}, the group $G^*/T^*$ (where $T^*$ is the torsion of $G^*$) is finitely generated if and only if $G^*$ has no denominators.
\end{corolario}

\begin{proof} We know from the proof of \Cref{teo:algebra} that $G^*/T^* \cong \varinjlim (G/J,\beta)$, where $G/J$ is a free group with a finite rank and $\beta$ is injective. By \Cref{obs:finitos}.(2), $G^*/T^*$ is finitely generated if and only if $\beta$ is an isomorphism. This is equivalent to saying that $\det(\beta) = \pm 1$, and by \Cref{teo:algebra} also to the fact that $G^*$ has no denominators.
\end{proof}

\section{Main results}\label{sec:5}

In this section we prove the main results of the paper, which read as follows.

\begin{teorema}
\label{thm:cota-manning}
Let $f \colon M \to M$ be a homeomorphism of a smooth manifold $M$. Suppose $K$ is an attractor of $f$. Then $\check H^1(K;\Z)$ has finite rational rank $r_1$ and finitely many denominators. Let $m_1$ denote the product of these denominators, taking $m_1=1$ if there are none. If $r_1>0$, then
\[
\htop(f|_K)\geq\frac{\log m_1}{r_1}.
\]
\end{teorema}

We remark that $\check{H}^1(K;\mathbb{Z})$ is a topological invariant, and even a homotopy type invariant. Hence the bound $(\log m_1)/r_1$ applies to any attractor $K'$ that is homotopy equivalent to $K$. Note that $r_1=\dim_\Q \check{H}^1(K;\mathbb{Q})$ since $\check{H}^1(K;\mathbb{Q})\cong \check{H}^1(K;\mathbb{Z})\otimes\Q$. We also point out that the finitude of the rational rank of $\check H^1(K;\Z)$ was already proven in \cite{MR3249272}.

\begin{ejemplo}\label{ej:sole} Let $f$ be a homeomorphism of a smooth manifold. Assume $f$ has an attractor $K$ homeomorphic, or even just homotopy equivalent, to an $n$-adic solenoid. Then $\htop(f|_K) \geq\log( p_1 \cdot \ldots \cdot p_s)$, where the $p_i$ are the prime divisors of $n$.

We check this. The cohomology of the $n$-adic solenoid in degree one has a rational rank $r_1 = 1$ and every element is infinitely divisible by $n$. Therefore the same is true of $\check{H}^1(K;\mathbb{Z})$. Hence \Cref{ej:p-adicos} shows that all the $p_i$ are denominators of $\check{H}^1(K;\mathbb{Z})$. The result follows. 

Notice that in this case the bound is attained. Indeed, given $m=p_1\cdot\ldots\cdot p_s$, the homeomorphism $g$ of $\mathbb{R}^3$ that carries the standard solid torus into its interior winding $m$ times monotonically has the $m$-adic solenoid $S_m$ as an attractor, and $g|_{S_m}$ has entropy $\log m$. The claim follows since the $n$-adic solenoid is homeomorphic to the $m$-adic solenoid (see \cite{AartsFokkink1991}). 
\end{ejemplo}

\begin{ejemplo} \label{ej:whitehead} The Whitehead continuum $K$ is constructed as the intersection of a nested sequence of solid tori following the pattern suggested in \Cref{fig:whitehead}.

\begin{figure}[htbp]
\centering
\includegraphics[width=0.9\linewidth]{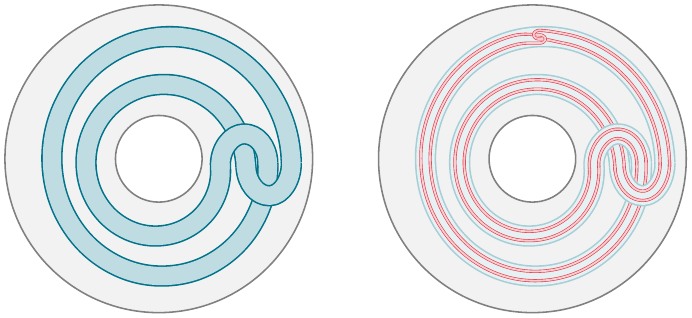}
\caption{Construction of the Whitehead continuum.}
\label{fig:whitehead}
\end{figure}

The cohomology $\check{H}^1(K;\mathbb{Z}) = 0$, so \Cref{thm:cota-manning} only says the trivial result that entropy of any attracting dynamics on $K$ is nonnegative. However, there is good reason for this. Recall that the bound provided by \Cref{thm:cota-manning} is independent of the embedding of $K$. It is proved in  \cite[Theorem~3.5, p. 40]{jubran1992chaotic} that the Whitehead continuum $K$ is homeomorphic to the Knaster continuum (see \Cref{fig:knaster}). The latter is a non-separating planar continuum, and this easily implies that it can be realized as an attractor of a flow that is stationary on it, having zero entropy.

\begin{figure}[htbp]
\centering
\tikzset{every picture/.style={line width=0.75pt}}

\begin{tikzpicture}[x=0.75pt,y=0.75pt,yscale=-1,xscale=1]

\draw[line cap=round,line join=round]
    (242,146)
    arc[start angle=180,end angle=360,radius=107]
    arc[start angle=0,end angle=180,radius={107/3}]
    arc[start angle=0,end angle=-180,radius={107/3}]
    arc[start angle=0,end angle=180,radius={107/9}]
    arc[start angle=180,end angle=360,radius={5*107/9}]
    arc[start angle=180,end angle=0,radius={107/9}]
    arc[start angle=0,end angle=-180,radius={7*107/9}]
    arc[start angle=0,end angle=180,radius={107/27}]
    arc[start angle=180,end angle=360,radius={23*107/27}]
    arc[start angle=0,end angle=180,radius={5*107/27}]
    arc[start angle=0,end angle=-180,radius={13*107/27}]
    arc[start angle=180,end angle=0,radius={107/27}]
    arc[start angle=180,end angle=360,radius={11*107/27}]
    arc[start angle=180,end angle=0,radius={7*107/27}]
    arc[start angle=0,end angle=-180,radius={25*107/27}]
    arc[start angle=0,end angle=180,radius={107/81}]
    arc[start angle=180,end angle=360,radius={77*107/81}]
    arc[start angle=0,end angle=180,radius={23*107/81}]
    arc[start angle=0,end angle=-180,radius={31*107/81}]
    arc[start angle=0,end angle=180,radius={5*107/81}]
    arc[start angle=180,end angle=360,radius={41*107/81}]
    arc[start angle=180,end angle=0,radius={13*107/81}]
    arc[start angle=0,end angle=-180,radius={67*107/81}]
    arc[start angle=180,end angle=0,radius={107/81}]
    arc[start angle=180,end angle=360,radius={65*107/81}]
    arc[start angle=0,end angle=180,radius={11*107/81}]
    arc[start angle=0,end angle=-180,radius={43*107/81}]
    arc[start angle=180,end angle=0,radius={7*107/81}]
    arc[start angle=180,end angle=360,radius={29*107/81}]
    arc[start angle=180,end angle=0,radius={25*107/81}]
    arc[start angle=0,end angle=-180,radius={79*107/81}]
    arc[start angle=0,end angle=180,radius={107/243}];

\end{tikzpicture}
\caption{The Knaster continuum, a non-separating planar continuum homeomorphic to the Whitehead continuum.}
\label{fig:knaster}
\end{figure}
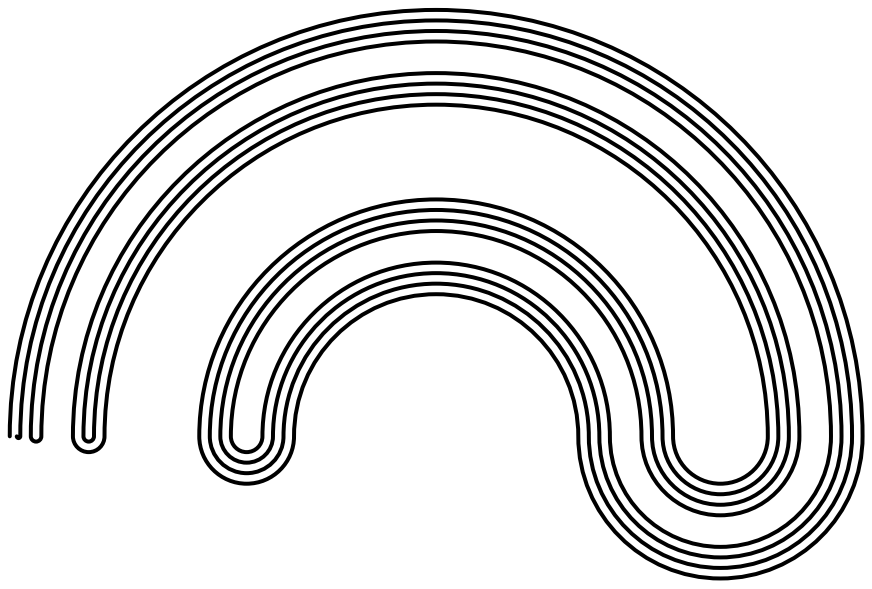

It is instructive to compare this with the results in \cite{MontealegreSanchezGabites}. The pattern shown in \Cref{fig:whitehead} can be realized in infinitely many different ways by $\mathcal{C}^{\infty}$ diffeomorphisms of $\mathbb{R}^3$, and so $K$ is an attractor for infinitely many $\mathcal{C}^{\infty}$ diffeomorphisms of $\mathbb{R}^3$. The results in  \cite{MontealegreSanchezGabites} imply that all of them have an entropy $\geq \log 2$ on the attractor. 
\end{ejemplo}

When the dynamics is smooth, analogous constraints can be extracted from the cohomology in every degree:

\begin{teorema}
\label{thm:cota-yomdin}
Let $f\colon M\to M$ be a $C^\infty$ diffeomorphism of a smooth manifold. Suppose $K$ is an attractor of $f$. For every $q\geq0$, the group $\check H^q(K;\Z)$ has finite rational rank $r_q$ and finitely many denominators. Let $m_q$ denote the product of the denominators of $\check H^q(K;\Z)$, taking $m_q=1$ if there are none. For every $q$ with $r_q>0$,
\[
\htop(f|_K)\geq\frac{\log m_q}{r_q}.
\]
\end{teorema}

\

Computing the denominators of a group can be difficult. The following corollary gives a sufficient condition for positive entropy that makes no mention of them:

\begin{corolario}
\label{cor:cohomologia-entropia-positiva}
Let $M$ be a smooth manifold, let $f\colon M\to M$ be a homeomorphism and let $K$ be an attractor of $f$. If $\check H^1(K;\Z)$ is not finitely generated, then
\[
\htop(f)>0.
\]
Moreover, if $f$ is a $C^\infty$ diffeomorphism, the same conclusion holds whenever $\check H^q(K;\Z)$ is not finitely generated for some $q\geq0$.
\end{corolario}

The proof of the two theorems is essentially the same. We begin by fixing some notation and establishing a lemma. 

Let $P$ be a compact manifold that is a trapping region for $f$. Let $T$ be the torsion subgroup of $H^q(P;\mathbb{Z})$. Set $g \coloneqq f|_P\colon P \to P$ and denote by $g^*$ the map induced by $g$ in $H^q(P;\mathbb{Z})$. As in \Cref{sec:denominadores}, let $J \coloneqq \bigcup_{n \geq 0} (g^*)^{-n}(T)$ and let $\beta$ be the map induced by $g^*$ in $H^q(P;\mathbb{Z})/J$.

\begin{lema} \label{lem:determinante} The determinant of $\beta$ is equal to the product of the nonzero eigenvalues of $g^*_{\mathbb{R}}$, the map induced by $g$ in $H^q(P;\mathbb{R})$. In particular, the number of nonzero eigenvalues of $g^*_{\mathbb{R}}$ equals the rank of $H^q(P;\mathbb{Z})/J$.
\end{lema}
\begin{proof} We first look at $g^*_{\mathbb{R}}$. Let $J_{\mathbb{R}}$ be the generalized kernel of $g^*_{\mathbb{R}}$; i.e. the subspace of $H^q(P;\mathbb{R})$ whose elements eventually go to zero under iteration of $g^*_{\mathbb{R}}$. The map $g^*_{\mathbb{R}}$ descends to an injective endomorphism $\beta_{\mathbb{R}}$ of $H^q(P;\mathbb{R})/J_{\mathbb{R}}$. Since this vector space is finite-dimensional, $\beta_{\mathbb{R}}$ is actually an isomorphism. One easily shows the following: if $u$ is the minimal polynomial of $g^*_{\mathbb{R}}$ and we factor it as $u = x^k v$ with $Q(0) \neq 0$, then $v$ is the minimal polynomial of $\beta_{\mathbb{R}}$. It follows that the eigenvalues of $\beta_{\mathbb{R}}$ are exactly the nonzero eigenvalues of $g^*_{\mathbb{R}}$ (all counted with multiplicity).

Let $\rho\colon H^q(P;\mathbb{Z}) \to H^q(P;\mathbb{R})$ be the homomorphism given by regarding a chain with integer coefficients as a chain with real coefficients. The universal coefficients theorem implies that $\rho$ injects the free part of $H^q(P;\mathbb{Z})$ as a maximal rank free abelian subgroup of the vector space $H^q(P;\mathbb{R})$ and its kernel is $T$, the torsion subgroup of $H^q(P;\mathbb{Z})$. The naturality of the universal coefficients theorem implies that $g^*_{\mathbb{R}} \circ \rho = \rho \circ g^*$ and, more generally, that $(g^*_{\mathbb{R}})^n \circ \rho = \rho \circ (g^*)^n$ for every $n$. It follows that an element $x \in H^q(P;\mathbb{Z})$ eventually falls into $T$ via an iterate of $g^*$ if and only if $\rho(x)$ eventually vanishes via an iterate of $g^*_{\mathbb{R}}$. Hence, $\rho$  descends to an injective homomorphism \[\overline{\rho}\colon H^q(P;\mathbb{Z})/J \longrightarrow H^q(P;\mathbb{R})/J_{\mathbb{R}}\] such that $\overline{\rho} \circ \beta = \beta_{\mathbb{R}} \circ \overline{\rho}$ and its image is a free abelian subgroup of maximal rank. Therefore the determinants of $\beta$ and $\beta_\mathbb{R}$ are the same. By the first paragraph of the proof, the latter is the product of the nonzero eigenvalues of $g^*_{\mathbb{R}}$. This concludes the argument.
\end{proof}

\begin{proof}[Proof of \Cref{thm:cota-manning}] Consider the inverse sequence \[
P\xlongleftarrow{g}P
\xlongleftarrow{g}P\xlongleftarrow{}\cdots
\] Its inverse limit $\tilde{K}$ is defined as the compact subset of $\prod_{n=-\infty}^0 P$ consisting of the negative semiorbits of $f$; i.e. all the sequences $(x_0,x_{-1},x_{-2},\ldots)$ such that $f(x_k) = x_{k+1}$ for each $k$. Any such sequence satisfies that $x_0 \in \bigcap_{k \geq 0} f^k(P) = K$. Conversely, any $x_0 \in K$ generates such a sequence via $(x_0,f^{-1}(x_0), f^{-2}(x_0),\ldots)$. Using this it is easy to check that the map $\tilde{K} \to K$ given by $(x_0,x_{-1},\ldots) \mapsto x_0$ is a homeomorphism. By the continuity property of \v{C}ech cohomology \cite[\S 73, p. 433ff.]{munkres} (and its invariance under homeomorphisms), for every $q\geq0$ we have that $\check{H}^q(K;\mathbb{Z})$ is isomorphic to the direct limit $\varinjlim\left(H^q(P;\Z),g^*\right)$.

Since the cohomology of a compact manifold is finitely generated, we can apply \Cref{teo:algebra} to $G = H^1(P;\mathbb{Z})$ and $\varphi =g^*$ to conclude that the denominators of $\check{H}^1(K;\mathbb{Z})$ are the prime divisors of $\det(\beta)$. Thus the product $m_1$ of the denominators is bounded above by $|\det(\beta)|$. In turn, by \Cref{lem:determinante}, $\det(\beta)$ is the product of the nonzero eigenvalues $\mu_1, \ldots, \mu_{r_1}$ of $g^*_{\mathbb{R}}$, the map induced by $g$ on $H^1(P;\mathbb{R})$. Notice that by \Cref{teo:algebra} there are exactly $r_1$ of them. By Manning's theorem we have $\log|\mu_i|\leq\htop(g)$, and so
\[
\log m_1\leq\log|\det \beta|=\sum_{i=1}^{r_1}\log|\mu_i|\leq r_1\,\htop(g) = r_1\,\htop(f|_K).
\]
\end{proof}

An entirely analogous argument, only replacing Manning's bound on entropy by that of Yomdin, proves \Cref{thm:cota-yomdin}.

\begin{proof}[Proof of \Cref{cor:cohomologia-entropia-positiva}] We first show a general property of a direct limit $G^* = \varinjlim (G,\varphi)$: if $G$ is finitely generated, the torsion of $G^*$ is finite. To check this notice that if $[x,n]$ is a torsion element of $G^*$, then $a\varphi^j(x)=0$ for some integers $a\geq1$ and $j\geq0$. Thus $\varphi^j(x)$ is a torsion element of $G$ and
\[
[x,n]=[\varphi^j(x),n+j]
\]
belongs to the union of the images $T_n^* \subseteq G^*$ of the torsion $T$ of $G$ under the maps $x\mapsto[x,n]$. Since $G$ is finitely generated, $T$ is finite. The $T_n^*$ then form an increasing sequence of finite subgroups, each with at most $|T|$ elements. It follows that the torsion of $G^*$ also consists at most of $|T|$ elements.

As shown in the proof of \Cref{thm:cota-manning}, each group $\check H^q(K;\Z)$ is (isomorphic to) the direct limit $G^*$ of $G=H^q(P;\mathbb{Z})$ bonded by $\varphi=g^*$. Since $H^q(P;\mathbb{Z})$ is finitely generated, it follows from the previous paragraph that the torsion $T^*$ of $G^* = \check{H}^q(K;\mathbb{Z})$ is finite.

Now suppose some $G^* = \check{H}^q(K;\mathbb{Z})$ is not finitely generated. Then $G^*/T^*$ cannot be finitely generated either, since otherwise lifts of a finite set of generators, together with the finitely many torsion elements, would generate $G^*$. By \Cref{cor:generacion-denominadores}, $G^* = \check{H}^q(K;\mathbb{Z})$ has at least one denominator. Then either \Cref{thm:cota-manning} or \Cref{thm:cota-yomdin} give the desired result.
\end{proof}

\section{Williams $1$-Solenoids}\label{sec:6}

We apply the preceding results to obtain lower bounds on the entropy of homeomorphisms having Williams solenoids as attractors. We first compute the bound for a specific example of Barge and Swanson, and then explain how the same argument applies to other Williams $1$-solenoids presented by maps of wedges of circles.

\begin{ejemplo}[Barge--Swanson solenoid]\label{ej:Barge-Swanson}
\label[ejemplo]{ej:barge-swanson}
Consider a wedge of two circles
\[
X=\mathbb{S}^1\vee \mathbb{S}^1,
\]
with common vertex $v$ and oriented loops $a$ and $b$. Following the presentation in \cite[Example 2.4]{BargeSwanson2007}, define a map $g\colon X\to X$ by
\[
g(a)=abba,\qquad g(b)=aba.
\]

These rules mean that $g$ fixes $v$ and sends $a$ to the concatenation of the loops $a,b,b,a$, and $b$ to the concatenation $a,b,a$, always preserving orientation. We construct $g$ by subdividing $a$ into four arcs and $b$ into three, and mapping each arc linearly around the indicated circle. All subdivision endpoints are mapped to $v$, giving a continuous surjective map.

Let $\widetilde X$ be the compact space defined as the inverse limit of $X$ bonded by the map $g$; i.e. 
\[
\widetilde{X} :=\varprojlim(X,g)=\left\{(x_0,x_1,\ldots)\in\prod_{n\geq0}X:g(x_{n+1})=x_n\text{ for every }n\geq0\right\}.
\]
It is equipped with a shift homeomorphism $\tilde{g}$, but we disregard it since we are only interested in it as a continuum. 

We compute the rational rank and denominators of $\check H^1(\widetilde{X};\Z)$. We have that $H^1(\tilde{X};\mathbb{Z}) \cong \mathbb{Z}^2$, with a basis dual to the loops $\{a,b\}$. In this basis the action of $g^*$ is given by the matrix 
\[
A=\begin{pmatrix}2&2\\2&1\end{pmatrix}.
\]
Since $\det A=-2$, $A\colon\Z^2\to\Z^2$ is injective and by \Cref{lem:denominadores-inyectivo}, the group $\check H^1(\widetilde X;\Z)$ is torsion-free, has rational rank $2$, and its only denominator is $2$. In particular, \Cref{cor:generacion-denominadores} implies that $\check H^1(\widetilde X;\Z)$ is not finitely generated.

Suppose that $\widetilde{X}$ is homeomorphically embedded in a smooth manifold $M$ as an attractor $K$ of a homeomorphism $f\colon M\to M$. Then, \Cref{thm:cota-manning} gives $\htop(f|_K)\geq (\log 2)/2$. We point out again that this bound does not depend on the manifold $M$, the embedding $K$ of $\tilde{X}$, or the precise dynamics of $f$. We do not know whether the bound $(\log 2)/2$ is sharp; i.e. if there exist embeddings of the Barge--Swanson solenoid that can be realized as an attractor with entropy $(\log 2)/{2}$.

For completeness, let us remark that this space can indeed be realized as an attractor. The pair $(X,g)$ is the elementary presentation considered in \cite[Example 2.4]{BargeSwanson2007}, and its inverse limit is a Williams solenoid. By Williams' realization theorem \cite[Theorem B]{Williams1974}, there exists a smooth manifold without boundary and a diffeomorphism having an expanding attractor homeomorphic to $\widetilde X$, with dynamics conjugate to $\widetilde g$. \Cref{fig:barge-swanson} shows a schematic picture of such a diffeomorphism in $\R^3$ acting on a tubular neighbourhood of the attractor (in the terminology of Bothe \cite{bothe1}).

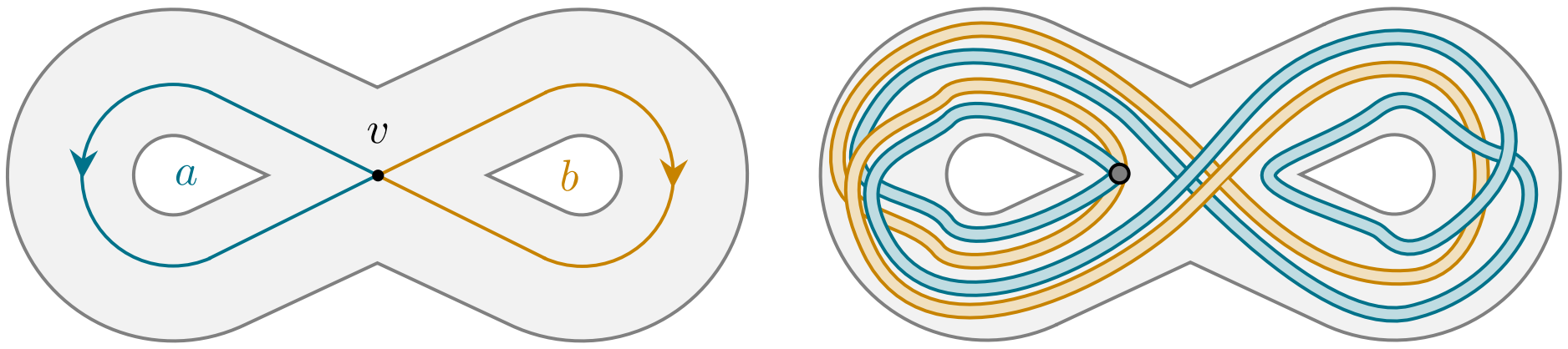
\begin{figure}[htbp]
\centering
\tikzset{every picture/.style={line width=0.75pt}} 

\begin{tikzpicture}[x=0.75pt,y=0.75pt,yscale=-1,xscale=1]

\draw  [color={rgb, 255:red, 128; green, 128; blue, 128 }  ,draw opacity=1 ][fill={rgb, 255:red, 128; green, 128; blue, 128 }  ,fill opacity=0.1 ] (362.18,87.8) .. controls (376.18,81.27) and (391.67,81.81) .. (404.61,87.96) -- (444.47,106.54) -- (484.65,87.81) .. controls (484.65,87.81) and (484.65,87.8) .. (484.66,87.8) .. controls (509.59,76.18) and (539.23,86.96) .. (550.85,111.9) .. controls (562.48,136.83) and (551.69,166.47) .. (526.76,178.1) .. controls (512.76,184.62) and (497.27,184.09) .. (484.32,177.94) -- (444.47,159.36) -- (404.29,178.09) .. controls (404.29,178.09) and (404.28,178.09) .. (404.28,178.1) .. controls (379.35,189.72) and (349.71,178.93) .. (338.09,154) .. controls (326.46,129.07) and (337.25,99.43) .. (362.18,87.8) -- cycle (388.28,122.13) -- (388.28,122.13) .. controls (385.19,120.69) and (381.51,120.58) .. (378.19,122.13) .. controls (372.21,124.92) and (369.63,132.02) .. (372.41,137.99) .. controls (375.2,143.97) and (382.3,146.55) .. (388.28,143.77) -- (411.48,132.95) -- (388.28,122.13) -- cycle (500.66,143.77) -- (500.66,143.77) .. controls (503.75,145.21) and (507.43,145.32) .. (510.75,143.77) .. controls (516.73,140.98) and (519.31,133.88) .. (516.53,127.91) .. controls (513.74,121.93) and (506.64,119.35) .. (500.66,122.13) -- (477.46,132.95) -- (500.66,143.77) -- cycle ;

\draw [color=figGreen  ,draw opacity=1 ][line width=3.75]    (423.2,132.72) .. controls (417.84,154.71) and (376.2,164.84) .. (368.84,155.65) .. controls (361.48,146.45) and (344.78,147.14) .. (339.87,135.41) .. controls (334.97,123.69) and (342.78,99.31) .. (371.98,90.81) .. controls (401.18,82.3) and (436.4,115.18) .. (452.15,132.54) ;

\draw [color=figGreen!25!white  ,draw opacity=1 ][line width=2.25]    (423.2,132.72) .. controls (417.84,154.71) and (376.2,164.84) .. (368.84,155.65) .. controls (361.48,146.45) and (344.78,147.14) .. (339.87,135.41) .. controls (334.97,123.69) and (342.78,99.31) .. (371.98,90.81) .. controls (401.18,82.3) and (436.4,115.18) .. (452.15,132.54) ;
 
\draw [color=figPurple  ,draw opacity=1 ][line width=3.75]    (423.2,132.72) .. controls (411.74,143.28) and (378.65,157.94) .. (371.52,147.37) .. controls (364.4,136.79) and (330.43,141.61) .. (351.03,111.99) .. controls (371.63,82.38) and (414.12,105.55) .. (425.06,115.21) .. controls (436.01,124.87) and (481.4,181.28) .. (510.69,174.44) .. controls (539.98,167.6) and (555.42,137.06) .. (540.73,128.3) ;

\draw [color=figPurple!25!white  ,draw opacity=1 ][line width=2.25]    (423.2,132.72) .. controls (411.74,143.28) and (378.65,157.94) .. (371.52,147.37) .. controls (364.4,136.79) and (330.43,141.61) .. (351.03,111.99) .. controls (371.63,82.38) and (414.12,105.55) .. (425.06,115.21) .. controls (436.01,124.87) and (481.4,181.28) .. (510.69,174.44) .. controls (539.98,167.6) and (555.42,137.06) .. (540.73,128.3) ;

\draw [color=figGreen  ,draw opacity=1 ][line width=3.75]    (454.74,135.46) .. controls (462.87,143.59) and (483.92,166.47) .. (511.28,163.65) .. controls (538.64,160.84) and (539.04,105.71) .. (510.88,101.69) .. controls (482.71,97.67) and (465.3,122.83) .. (442.77,144.39) .. controls (420.24,165.96) and (365.84,192.36) .. (348.13,155.98) .. controls (330.43,119.61) and (363.58,117.36) .. (370.99,108.99) .. controls (378.39,100.62) and (425.06,112.21) .. (423.2,132.72) ;

\draw [color=figGreen!25!white  ,draw opacity=1 ][line width=2.25]    (454.74,135.46) .. controls (462.87,143.59) and (483.92,166.47) .. (511.28,163.65) .. controls (538.64,160.84) and (539.04,105.71) .. (510.88,101.69) .. controls (482.71,97.67) and (465.3,122.83) .. (442.77,144.39) .. controls (420.24,165.96) and (365.84,192.36) .. (348.13,155.98) .. controls (330.43,119.61) and (363.58,117.36) .. (370.99,108.99) .. controls (378.39,100.62) and (425.06,112.21) .. (423.2,132.72) ;

\draw  [color={rgb, 255:red, 128; green, 128; blue, 128 }  ,draw opacity=1 ][fill={rgb, 255:red, 128; green, 128; blue, 128 }  ,fill opacity=0.1 ] (118.1,88.03) .. controls (132.1,81.5) and (147.59,82.04) .. (160.54,88.18) -- (200.39,106.77) -- (240.57,88.03) .. controls (240.57,88.03) and (240.57,88.03) .. (240.58,88.03) .. controls (265.51,76.4) and (295.15,87.19) .. (306.77,112.12) .. controls (318.4,137.06) and (307.61,166.69) .. (282.68,178.32) .. controls (268.68,184.85) and (253.19,184.31) .. (240.24,178.17) -- (200.39,159.58) -- (160.21,178.32) .. controls (160.21,178.32) and (160.2,178.32) .. (160.2,178.32) .. controls (135.27,189.95) and (105.63,179.16) .. (94.01,154.23) .. controls (82.38,129.29) and (93.17,99.66) .. (118.1,88.03) -- cycle (144.2,122.36) -- (144.2,122.36) .. controls (141.11,120.92) and (137.43,120.81) .. (134.11,122.36) .. controls (128.13,125.14) and (125.55,132.25) .. (128.33,138.22) .. controls (131.12,144.19) and (138.22,146.78) .. (144.2,143.99) -- (167.4,133.18) -- (144.2,122.36) -- cycle (256.58,143.99) -- (256.58,143.99) .. controls (259.67,145.43) and (263.35,145.55) .. (266.67,143.99) .. controls (272.65,141.21) and (275.23,134.11) .. (272.45,128.13) .. controls (269.66,122.16) and (262.56,119.57) .. (256.58,122.36) -- (233.38,133.18) -- (256.58,143.99) -- cycle ;

\draw [color=figPurple  ,draw opacity=1 ]   (149.95,108.13) -- (200.39,133.18) ;

\draw [color=figPurple  ,draw opacity=1 ]   (149.8,158.25) -- (200.39,133.18) ;

\draw  [draw opacity=0] (150.36,158.04) .. controls (146.92,159.59) and (143.1,160.46) .. (139.09,160.46) .. controls (123.96,160.46) and (111.7,148.24) .. (111.7,133.18) .. controls (111.7,118.11) and (123.96,105.9) .. (139.09,105.9) .. controls (143.26,105.9) and (147.21,106.83) .. (150.75,108.49) -- (139.09,133.18) -- cycle ; \draw  [color=figPurple  ,draw opacity=1 ] (150.36,158.04) .. controls (146.92,159.59) and (143.1,160.46) .. (139.09,160.46) .. controls (123.96,160.46) and (111.7,148.24) .. (111.7,133.18) .. controls (111.7,118.11) and (123.96,105.9) .. (139.09,105.9) .. controls (143.26,105.9) and (147.21,106.83) .. (150.75,108.49) ;  
 
\draw [color=figGreen  ,draw opacity=1 ]   (251.02,158.33) -- (200.58,133.28) ;

\draw [color=figGreen  ,draw opacity=1 ]   (251.17,108.2) -- (200.58,133.28) ;

\draw  [draw opacity=0] (250.62,108.41) .. controls (254.05,106.86) and (257.87,106) .. (261.89,106) .. controls (277.01,106) and (289.27,118.21) .. (289.27,133.28) .. controls (289.27,148.35) and (277.01,160.56) .. (261.89,160.56) .. controls (257.71,160.56) and (253.76,159.63) .. (250.22,157.97) -- (261.89,133.28) -- cycle ; \draw  [color=figGreen  ,draw opacity=1 ] (250.62,108.41) .. controls (254.05,106.86) and (257.87,106) .. (261.89,106) .. controls (277.01,106) and (289.27,118.21) .. (289.27,133.28) .. controls (289.27,148.35) and (277.01,160.56) .. (261.89,160.56) .. controls (257.71,160.56) and (253.76,159.63) .. (250.22,157.97) ;  

\draw  [fill=black  ,fill opacity=1 ] (201.86,133.28) .. controls (201.86,132.58) and (201.28,132.01) .. (200.58,132.01) .. controls (199.88,132.01) and (199.31,132.58) .. (199.31,133.28) .. controls (199.31,133.98) and (199.88,134.55) .. (200.58,134.55) .. controls (201.28,134.55) and (201.86,133.98) .. (201.86,133.28) -- cycle ;

\draw [color=figPurple  ,draw opacity=1 ]   (111.91,131.02) -- (111.89,131.39) ;
\draw [shift={(111.72,134.39)}, rotate = 273.29] [fill=figPurple  ,fill opacity=1 ][line width=0.08]  [draw opacity=0] (8.93,-4.29) -- (0,0) -- (8.93,4.29) -- (5.93,0) -- cycle    ;

\draw [color=figGreen  ,draw opacity=1 ]   (289.16,134.57) ;
\draw [shift={(289.06,137.22)}, rotate = 272.05] [fill=figGreen  ,fill opacity=1 ][line width=0.08]  [draw opacity=0] (8.93,-4.29) -- (0,0) -- (8.93,4.29) -- (5.93,0) -- cycle    ;

\draw [color=figPurple  ,draw opacity=1 ][line width=3.75]    (537.49,127) .. controls (521.46,122.73) and (514,103.38) .. (500.59,113.57) .. controls (487.17,123.76) and (466.02,128.28) .. (468.09,134.03) .. controls (470.16,139.78) and (496.83,147.37) .. (500.74,149.9) .. controls (504.65,152.43) and (509.48,162.31) .. (528.33,144.61) .. controls (547.18,126.91) and (539.23,114.05) .. (534.08,106.9) .. controls (528.93,99.76) and (517.98,86.24) .. (491.91,93.97) .. controls (465.84,101.69) and (459.83,118.64) .. (437.3,140.21) .. controls (414.76,161.78) and (370.34,181.09) .. (353.93,154.05) .. controls (337.51,127.01) and (364.23,124.54) .. (372.27,116.18) .. controls (380.32,107.81) and (413.31,121.69) .. (423.2,132.72) ;

\draw [color=figPurple!25!white  ,draw opacity=1 ][line width=2.25]    (537.49,127) .. controls (521.46,122.73) and (514,103.38) .. (500.59,113.57) .. controls (487.17,123.76) and (466.02,128.28) .. (468.09,134.03) .. controls (470.16,139.78) and (496.83,147.37) .. (500.74,149.9) .. controls (504.65,152.43) and (509.48,162.31) .. (528.33,144.61) .. controls (547.18,126.91) and (539.23,114.05) .. (534.08,106.9) .. controls (528.93,99.76) and (517.98,86.24) .. (491.91,93.97) .. controls (465.84,101.69) and (459.83,118.64) .. (437.3,140.21) .. controls (414.76,161.78) and (370.34,181.09) .. (353.93,154.05) .. controls (337.51,127.01) and (364.23,124.54) .. (372.27,116.18) .. controls (380.32,107.81) and (413.31,121.69) .. (423.2,132.72) ;

\draw  [fill={rgb, 255:red, 126; green, 126; blue, 126 }  ,fill opacity=1 ] (426.01,132.72) .. controls (426.01,131.17) and (424.75,129.92) .. (423.2,129.92) .. controls (421.66,129.92) and (420.4,131.17) .. (420.4,132.72) .. controls (420.4,134.26) and (421.66,135.52) .. (423.2,135.52) .. controls (424.75,135.52) and (426.01,134.26) .. (426.01,132.72) -- cycle ;

\node[anchor=center,inner sep=0.75pt] at (200.58,120.61) {$v$};

\node[anchor=center,inner sep=0.75pt,color=figPurple] at (143,133.18) {$a$};

\node[anchor=center,inner sep=0.75pt,color=figGreen] at (257.98,133.18) {$b$};

\pgfresetboundingbox
\path[use as bounding box] (87,80) rectangle (557,186);

\end{tikzpicture}
\caption{Realization of the the Barge--Swanson solenoid as an attractor.}
\label{fig:barge-swanson}
\end{figure}

We notice that $\widetilde{X}$ can also be realized as an attractor in a manifold using the construction from \cite[Theorem~2.1]{Kato1998}.  
\end{ejemplo}

The preceding example illustrates a general construction involving the so-called Williams $1$-solenoids. These spaces are compacta homeomorphic to inverse limit spaces of finite wedges of circles with a single bonding map (see \cite{Williams1967,Williams1970}). The obstruction in the preceding example extends to this family of spaces. Consider a wedge $X$ of $r\geq1$ circles and a continuous map $g\colon X\to X$. Let $A$ be the matrix of
\[
g_*\colon H_1(X;\Z)\to H_1(X;\Z)
\]
in the basis given by the oriented loops. The same computation as in \Cref{ej:barge-swanson}, gives
\[
\check H^1\bigl(\varprojlim(X,g);\Z\bigr)\cong\varinjlim(\Z^r,A^{\mathsf T}).
\]

Suppose that $|\det A|>1$. Since $\det(A^{\mathsf T})=\det A\neq0$, the endomorphism $A^{\mathsf T}\colon\Z^r\to\Z^r$ is injective. By \Cref{lem:denominadores-inyectivo}, this direct limit is torsion-free and its denominators are precisely the prime divisors of $\det A$. There is at least one such prime, so \Cref{cor:generacion-denominadores} implies that
\[
\check H^1\bigl(\varprojlim(X,g);\Z\bigr)
\]
is not finitely generated.

Consequently, by \Cref{cor:cohomologia-entropia-positiva}, any Williams solenoid admitting such a presentation with $|\det A|>1$ cannot be realized as an attractor of a zero-entropy homeomorphism of a smooth manifold. As before, this obstruction depends only on the topology of the Williams solenoid, independently of the ambient manifold, its embedding and of the particular attracting dynamics. We can summarize this discussion in the following result.

\begin{proposicion}
    Let $K=\varprojlim (X,g)$ be a Williams solenoid, where $X$ is a finite wedge of circles and $g:X\rightarrow X$ a continuous map. Suppose that $|\det g_{*,1}|>1$, where $g_{*,1}$ denotes the induced map in one dimensional integral homology. Then, every homeomorphism $f$ of a smooth manifold having $K$ as an attractor has positive topological entropy. 
\end{proposicion}

\section{Entropy of continuous maps}\label{sec:7}

We now consider whether \Cref{thm:cota-manning} remains true for continuous maps. Its proof also applies when $f$ is only assumed to be continuous, provided that $f|_K\colon K\to K$ is a homeomorphism. Indeed, the construction of the trapping neighbourhood $P$ and the application of Manning's theorem do not require $f$ to be invertible. The homeomorphism assumption is only needed on $K$ to identify $K$ with $\varprojlim(P,g)$, where $g=f|_P$: every coordinate of a sequence in this inverse limit belongs to $K$, and each point of $K$ has a unique backward orbit in $K$. The remaining cohomological and algebraic arguments are unchanged. We therefore obtain the following extension.

\begin{teorema}
\label{thm:cota-manning-continua}
Let $f\colon M\to M$ be a continuous map of a smooth manifold $M$. Suppose $K$ is an attractor of $f$ and $f|_K\colon K\to K$ is a homeomorphism. Then $\check H^1(K;\Z)$ has finite rational rank $r_1$ and has finitely many denominators. Let $m_1$ denote the product of these denominators, taking $m_1=1$ if there are none. If $r_1>0$, then
\[
\htop(f|_K)\geq\frac{\log m_1}{r_1}.
\]
\end{teorema}

Without the assumption that $f|_K$ is a homeomorphism, however, even the conclusion that zero entropy forces $\check H^1(K;\Z)$ to be finitely generated can fail. The following example illustrates this: we construct a continuous map with zero topological entropy having an attractor $K$ whose first integral Čech cohomology is not finitely generated.

\begin{ejemplo}[A zero-entropy continuous map with an attractor whose cohomology is not finitely generated]
\label{ej:atractor-continuo}
We construct a continuous map of a compact smooth manifold with boundary having zero topological entropy and an attractor $K$ such that $\check H^1(K;\Z)$ is not finitely generated.

In $\mathbb{R}^2$ let $K$ be the Hawaiian earring $H$ with a closed segment $I$ attached at the common point of the circles as depicted in \Cref{fig:aplicacion-contraejemplo}. Let $D\subseteq\mathbb{R}^2$ be a $2$-cell containing $K$ in its interior. Consider a continuous map $f:D\rightarrow D$ defined as the composition of the map $\pi:D\rightarrow I$ followed by $\gamma:I\rightarrow K\subseteq D$ geometrically defined as follows.
\begin{itemize}
    \item $\pi$ projects every point not in $I$ to the nearest point in $I$ as shown in \Cref{fig:aplicacion-contraejemplo}. Notice that $\pi$ collapses all the points of the Hawaiian earring into the tangency point.
    \item $\gamma$ rolls the left half of $I$ onto the Hawaiian earring in the obvious way and stretches the right half of $I$ onto $I$ as shown in \Cref{fig:gamma-contraejemplo}.
\end{itemize}

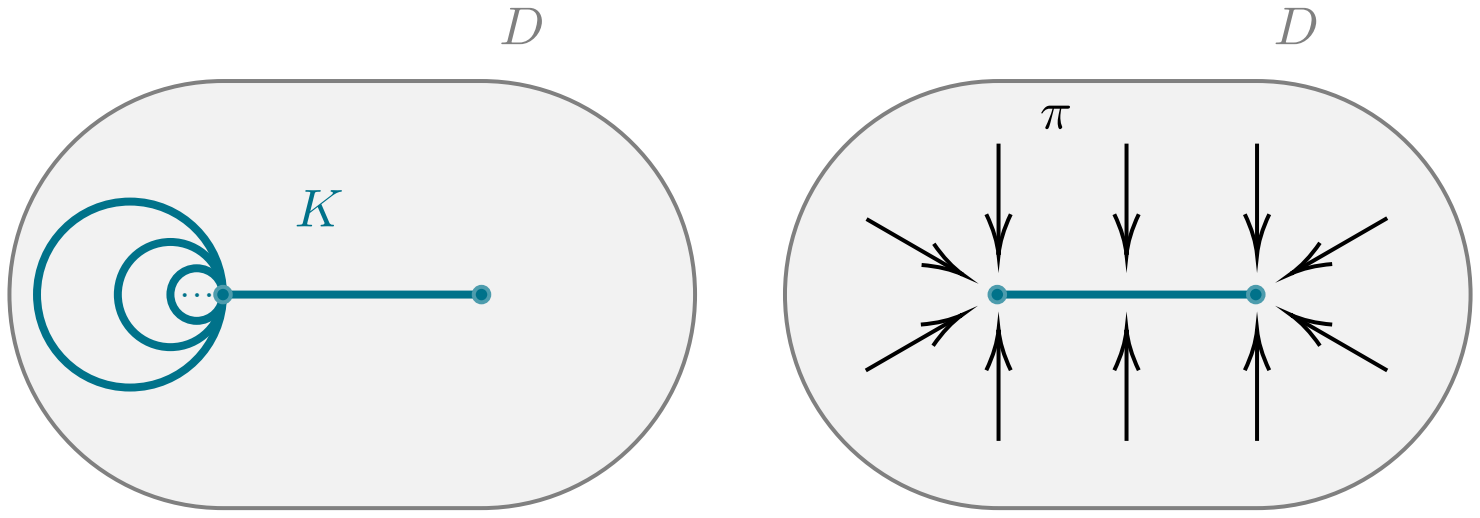
\begin{figure}[htbp]
\centering
\mbox{\tikzset{every picture/.style={line width=0.75pt}} 

\begin{tikzpicture}[x=0.7pt,y=0.7pt,yscale=-1,xscale=1]

\draw  [color={rgb, 255:red, 128; green, 128; blue, 128 }  ,draw opacity=1 ][fill={rgb, 255:red, 128; green, 128; blue, 128 }  ,fill opacity=0.1 ] (302.44,209) .. controls (270.73,209) and (245.03,183.29) .. (245.03,151.58) .. controls (245.03,119.87) and (270.73,94.17) .. (302.44,94.17) -- (371.92,94.17) .. controls (371.93,94.17) and (371.94,94.17) .. (371.94,94.17) .. controls (403.65,94.17) and (429.36,119.87) .. (429.36,151.58) .. controls (429.36,183.29) and (403.65,209) .. (371.94,209) -- (302.44,209) -- cycle ;
\draw [color=figPurple  ,draw opacity=1 ][line width=1.5]    (302.44,151.58) -- (371.94,151.58) ;
\draw  [color=figPurple  ,draw opacity=1 ][line width=1.5]  (252.44,151.58) .. controls (252.44,137.78) and (263.64,126.58) .. (277.44,126.58) .. controls (291.25,126.58) and (302.44,137.78) .. (302.44,151.58) .. controls (302.44,165.39) and (291.25,176.58) .. (277.44,176.58) .. controls (263.64,176.58) and (252.44,165.39) .. (252.44,151.58) -- cycle ;
\draw  [color=figPurple  ,draw opacity=1 ][line width=1.5]  (274.17,151.58) .. controls (274.17,143.77) and (280.5,137.44) .. (288.31,137.44) .. controls (296.11,137.44) and (302.44,143.77) .. (302.44,151.58) .. controls (302.44,159.39) and (296.11,165.72) .. (288.31,165.72) .. controls (280.5,165.72) and (274.17,159.39) .. (274.17,151.58) -- cycle ;
\draw  [color=figPurple  ,draw opacity=1 ][line width=1.5]  (288.31,151.58) .. controls (288.31,147.68) and (291.47,144.51) .. (295.37,144.51) .. controls (299.28,144.51) and (302.44,147.68) .. (302.44,151.58) .. controls (302.44,155.49) and (299.28,158.65) .. (295.37,158.65) .. controls (291.47,158.65) and (288.31,155.49) .. (288.31,151.58) -- cycle ;
\draw  [color=figGray  ,draw opacity=1 ][fill=figPurple  ,fill opacity=1 ] (300.36,151.58) .. controls (300.36,150.43) and (301.29,149.5) .. (302.44,149.5) .. controls (303.6,149.5) and (304.53,150.43) .. (304.53,151.58) .. controls (304.53,152.74) and (303.6,153.67) .. (302.44,153.67) .. controls (301.29,153.67) and (300.36,152.74) .. (300.36,151.58) -- cycle ;
\draw  [color=figGray  ,draw opacity=1 ][fill=figPurple  ,fill opacity=1 ] (369.86,151.58) .. controls (369.86,150.43) and (370.79,149.5) .. (371.94,149.5) .. controls (373.1,149.5) and (374.03,150.43) .. (374.03,151.58) .. controls (374.03,152.74) and (373.1,153.67) .. (371.94,153.67) .. controls (370.79,153.67) and (369.86,152.74) .. (369.86,151.58) -- cycle ;

\draw (289,149.58) node [anchor=north west][inner sep=0.75pt]  [font=\tiny,color=figPurple  ,opacity=1 ]  {$...$};
\draw (320.1,121.89) node [anchor=north west][inner sep=0.75pt]  [color=figPurple  ,opacity=1 ]  {$K$};
\draw (375.1,72.89) node [anchor=north west][inner sep=0.75pt]  [color={rgb, 255:red, 128; green, 128; blue, 128 }  ,opacity=1 ]  {$D$};

\end{tikzpicture}
\hspace{0.1cm}
\tikzset{every picture/.style={line width=0.75pt}} 

\begin{tikzpicture}[x=0.7pt,y=0.7pt,yscale=-1,xscale=1]

\draw  [color={rgb, 255:red, 128; green, 128; blue, 128 }  ,draw opacity=1 ][fill={rgb, 255:red, 128; green, 128; blue, 128 }  ,fill opacity=0.1 ] (302.78,209) .. controls (271.07,209) and (245.36,183.29) .. (245.36,151.58) .. controls (245.36,119.87) and (271.07,94.17) .. (302.78,94.17) -- (372.26,94.17) .. controls (372.26,94.17) and (372.27,94.17) .. (372.28,94.17) .. controls (403.99,94.17) and (429.69,119.87) .. (429.69,151.58) .. controls (429.69,183.29) and (403.99,209) .. (372.28,209) -- (302.78,209) -- cycle ;
\draw [color=figPurple  ,draw opacity=1 ][line width=1.5]    (302.44,151.58) -- (371.94,151.58) ;
\draw  [color=figGray  ,draw opacity=1 ][fill=figPurple  ,fill opacity=1 ] (300.36,151.58) .. controls (300.36,150.43) and (301.29,149.5) .. (302.44,149.5) .. controls (303.6,149.5) and (304.53,150.43) .. (304.53,151.58) .. controls (304.53,152.74) and (303.6,153.67) .. (302.44,153.67) .. controls (301.29,153.67) and (300.36,152.74) .. (300.36,151.58) -- cycle ;
\draw  [color=figGray  ,draw opacity=1 ][fill=figPurple  ,fill opacity=1 ] (369.86,151.58) .. controls (369.86,150.43) and (370.79,149.5) .. (371.94,149.5) .. controls (373.1,149.5) and (374.03,150.43) .. (374.03,151.58) .. controls (374.03,152.74) and (373.1,153.67) .. (371.94,153.67) .. controls (370.79,153.67) and (369.86,152.74) .. (369.86,151.58) -- cycle ;
\draw    (302.78,111) -- (302.78,138.92) ;
\draw [shift={(302.78,140.92)}, rotate = 270] [color={rgb, 255:red, 0; green, 0; blue, 0 }  ][line width=0.75]    (10.93,-3.29) .. controls (6.95,-1.4) and (3.31,-0.3) .. (0,0) .. controls (3.31,0.3) and (6.95,1.4) .. (10.93,3.29)   ;
\draw    (372.28,111) -- (372.28,138.92) ;
\draw [shift={(372.28,140.92)}, rotate = 270] [color={rgb, 255:red, 0; green, 0; blue, 0 }  ][line width=0.75]    (10.93,-3.29) .. controls (6.95,-1.4) and (3.31,-0.3) .. (0,0) .. controls (3.31,0.3) and (6.95,1.4) .. (10.93,3.29)   ;
\draw    (302.78,190.92) -- (302.78,163) ;
\draw [shift={(302.78,161)}, rotate = 90] [color={rgb, 255:red, 0; green, 0; blue, 0 }  ][line width=0.75]    (10.93,-3.29) .. controls (6.95,-1.4) and (3.31,-0.3) .. (0,0) .. controls (3.31,0.3) and (6.95,1.4) .. (10.93,3.29)   ;
\draw    (337.19,190.92) -- (337.19,163) ;
\draw [shift={(337.19,161)}, rotate = 90] [color={rgb, 255:red, 0; green, 0; blue, 0 }  ][line width=0.75]    (10.93,-3.29) .. controls (6.95,-1.4) and (3.31,-0.3) .. (0,0) .. controls (3.31,0.3) and (6.95,1.4) .. (10.93,3.29)   ;
\draw    (372.28,190.92) -- (372.28,163) ;
\draw [shift={(372.28,161)}, rotate = 90] [color={rgb, 255:red, 0; green, 0; blue, 0 }  ][line width=0.75]    (10.93,-3.29) .. controls (6.95,-1.4) and (3.31,-0.3) .. (0,0) .. controls (3.31,0.3) and (6.95,1.4) .. (10.93,3.29)   ;
\draw    (337.19,111) -- (337.19,138.92) ;
\draw [shift={(337.19,140.92)}, rotate = 270] [color={rgb, 255:red, 0; green, 0; blue, 0 }  ][line width=0.75]    (10.93,-3.29) .. controls (6.95,-1.4) and (3.31,-0.3) .. (0,0) .. controls (3.31,0.3) and (6.95,1.4) .. (10.93,3.29)   ;
\draw    (407.28,131.03) -- (383.1,144.99) ;
\draw [shift={(381.37,145.99)}, rotate = 330] [color={rgb, 255:red, 0; green, 0; blue, 0 }  ][line width=0.75]    (10.93,-3.29) .. controls (6.95,-1.4) and (3.31,-0.3) .. (0,0) .. controls (3.31,0.3) and (6.95,1.4) .. (10.93,3.29)   ;
\draw    (407.28,171.99) -- (383.1,158.03) ;
\draw [shift={(381.37,157.03)}, rotate = 30] [color={rgb, 255:red, 0; green, 0; blue, 0 }  ][line width=0.75]    (10.93,-3.29) .. controls (6.95,-1.4) and (3.31,-0.3) .. (0,0) .. controls (3.31,0.3) and (6.95,1.4) .. (10.93,3.29)   ;
\draw    (267.29,131.28) -- (291.47,145.24) ;
\draw [shift={(293.2,146.24)}, rotate = 210] [color={rgb, 255:red, 0; green, 0; blue, 0 }  ][line width=0.75]    (10.93,-3.29) .. controls (6.95,-1.4) and (3.31,-0.3) .. (0,0) .. controls (3.31,0.3) and (6.95,1.4) .. (10.93,3.29)   ;
\draw    (267.09,171.99) -- (291.27,158.03) ;
\draw [shift={(293,157.03)}, rotate = 150] [color={rgb, 255:red, 0; green, 0; blue, 0 }  ][line width=0.75]    (10.93,-3.29) .. controls (6.95,-1.4) and (3.31,-0.3) .. (0,0) .. controls (3.31,0.3) and (6.95,1.4) .. (10.93,3.29)   ;

\draw (375.1,72.89) node [anchor=north west][inner sep=0.75pt]  [color={rgb, 255:red, 128; green, 128; blue, 128 }  ,opacity=1 ]  {$D$};
\draw (312.28,99.19) node [anchor=north west][inner sep=0.75pt]    {$\pi $};

\end{tikzpicture}}
\caption{The attractor $K$ inside $D$ and the projection
    $\pi$ onto the interval.}
\label{fig:aplicacion-contraejemplo}
\end{figure}

By construction $K$ is an attractor of $f$ and the two endpoints of the segment, say $a$ and $b$, are fixed and it is easy to see that $\NW(f)=\{a,b\}$. Therefore, \cite[Proposition~2.52]{Bruin2023} ensures that
\[
\htop(f)=\htop(f|_{\NW(f)})=0.
\]

Notice that 
\[
\check H^1(K;\Z)\cong\check H^1(H;\Z)\cong \bigoplus_{n\geq1}\Z,
\]
and, hence, $\check{H}^1(K;\mathbb{Z})$ is not finitely generated.

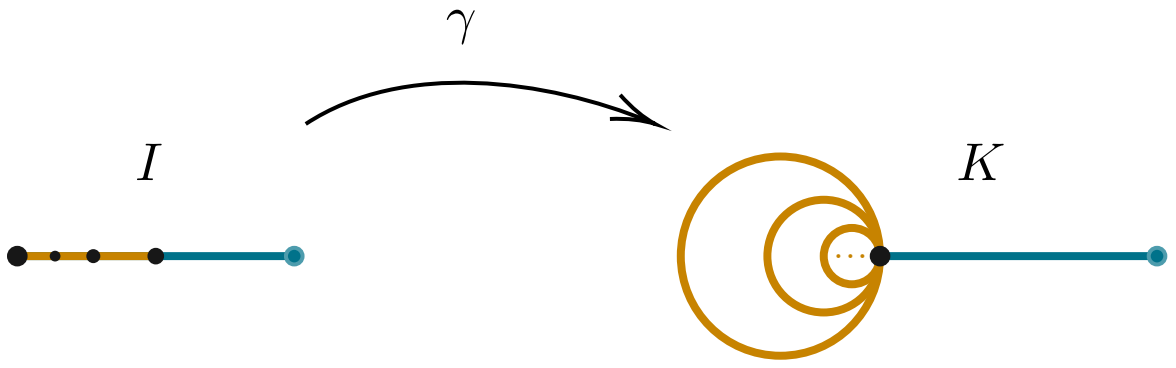
\begin{figure}[htbp]
\centering
\tikzset{every picture/.style={line width=0.75pt}} 

\begin{tikzpicture}[x=0.75pt,y=0.75pt,yscale=-1,xscale=1]

\draw [color=figPurple  ,draw opacity=1 ][line width=1.5]    (85.94,151.58) -- (155.44,151.58) ;
\draw [color=figGreen  ,draw opacity=1 ][line width=1.5]    (85.94,151.58) -- (119.44,151.58) ;
\draw [color=figPurple  ,draw opacity=1 ][line width=1.5]    (302.44,151.58) -- (371.94,151.58) ;
\draw  [color=figGreen  ,draw opacity=1 ][line width=1.5]  (252.44,151.58) .. controls (252.44,137.78) and (263.64,126.58) .. (277.44,126.58) .. controls (291.25,126.58) and (302.44,137.78) .. (302.44,151.58) .. controls (302.44,165.39) and (291.25,176.58) .. (277.44,176.58) .. controls (263.64,176.58) and (252.44,165.39) .. (252.44,151.58) -- cycle ;
\draw  [color=figGreen  ,draw opacity=1 ][line width=1.5]  (274.17,151.58) .. controls (274.17,143.77) and (280.5,137.44) .. (288.31,137.44) .. controls (296.11,137.44) and (302.44,143.77) .. (302.44,151.58) .. controls (302.44,159.39) and (296.11,165.72) .. (288.31,165.72) .. controls (280.5,165.72) and (274.17,159.39) .. (274.17,151.58) -- cycle ;
\draw  [color=figGreen  ,draw opacity=1 ][line width=1.5]  (288.31,151.58) .. controls (288.31,147.68) and (291.47,144.51) .. (295.37,144.51) .. controls (299.28,144.51) and (302.44,147.68) .. (302.44,151.58) .. controls (302.44,155.49) and (299.28,158.65) .. (295.37,158.65) .. controls (291.47,158.65) and (288.31,155.49) .. (288.31,151.58) -- cycle ;
\draw  [color=figDarkRed  ,draw opacity=1 ][fill=figRed  ,fill opacity=1 ] (300.36,151.58) .. controls (300.36,150.43) and (301.29,149.5) .. (302.44,149.5) .. controls (303.6,149.5) and (304.53,150.43) .. (304.53,151.58) .. controls (304.53,152.74) and (303.6,153.67) .. (302.44,153.67) .. controls (301.29,153.67) and (300.36,152.74) .. (300.36,151.58) -- cycle ;
\draw  [color=figGray  ,draw opacity=1 ][fill=figPurple  ,fill opacity=1 ] (369.86,151.58) .. controls (369.86,150.43) and (370.79,149.5) .. (371.94,149.5) .. controls (373.1,149.5) and (374.03,150.43) .. (374.03,151.58) .. controls (374.03,152.74) and (373.1,153.67) .. (371.94,153.67) .. controls (370.79,153.67) and (369.86,152.74) .. (369.86,151.58) -- cycle ;
\draw  [color=figDarkRed  ,draw opacity=1 ][fill=figRed  ,fill opacity=1 ] (83.86,151.58) .. controls (83.86,150.43) and (84.79,149.5) .. (85.94,149.5) .. controls (87.1,149.5) and (88.03,150.43) .. (88.03,151.58) .. controls (88.03,152.74) and (87.1,153.67) .. (85.94,153.67) .. controls (84.79,153.67) and (83.86,152.74) .. (83.86,151.58) -- cycle ;
\draw  [color=figGray  ,draw opacity=1 ][fill=figPurple  ,fill opacity=1 ] (153.36,151.58) .. controls (153.36,150.43) and (154.29,149.5) .. (155.44,149.5) .. controls (156.6,149.5) and (157.53,150.43) .. (157.53,151.58) .. controls (157.53,152.74) and (156.6,153.67) .. (155.44,153.67) .. controls (154.29,153.67) and (153.36,152.74) .. (153.36,151.58) -- cycle ;
\draw  [draw opacity=0][fill=figRed  ,fill opacity=1 ] (118.61,151.58) .. controls (118.61,150.43) and (119.54,149.5) .. (120.69,149.5) .. controls (121.85,149.5) and (122.78,150.43) .. (122.78,151.58) .. controls (122.78,152.74) and (121.85,153.67) .. (120.69,153.67) .. controls (119.54,153.67) and (118.61,152.74) .. (118.61,151.58) -- cycle ;
\draw  [draw opacity=0][fill=figRed  ,fill opacity=1 ] (103.27,151.58) .. controls (103.27,150.61) and (104.06,149.83) .. (105.02,149.83) .. controls (105.99,149.83) and (106.78,150.61) .. (106.78,151.58) .. controls (106.78,152.55) and (105.99,153.34) .. (105.02,153.34) .. controls (104.06,153.34) and (103.27,152.55) .. (103.27,151.58) -- cycle ;
\draw  [draw opacity=0][fill=figRed  ,fill opacity=1 ] (94.08,151.58) .. controls (94.08,150.84) and (94.69,150.23) .. (95.43,150.23) .. controls (96.18,150.23) and (96.78,150.84) .. (96.78,151.58) .. controls (96.78,152.33) and (96.18,152.93) .. (95.43,152.93) .. controls (94.69,152.93) and (94.08,152.33) .. (94.08,151.58) -- cycle ;
\draw (158.33,118.42) .. controls (182.83,102.33) and (218.86,107.29) .. (244.45,117.77);
\draw[shift={(246,118.42)},rotate=203.04,color=black,line width=0.75] (10.93,-3.29) .. controls (6.95,-1.4) and (3.31,-0.3) .. (0,0) .. controls (3.31,0.3) and (6.95,1.4) .. (10.93,3.29);

\draw (289.0,149.58) node [anchor=north west][inner sep=0.75pt]  [font=\tiny,color=figGreen  ,opacity=1 ]  {$...$};
\draw (320.1,121.89) node [anchor=north west][inner sep=0.75pt]  [color=black  ,opacity=1 ]  {$K$};
\draw (192,88.4) node [anchor=north west][inner sep=0.75pt]    {$\gamma $};
\node[anchor=north east,inner sep=0.75pt,color=black] at (123.94,121.89) {$I$};

\end{tikzpicture}
\caption{The map $\gamma\colon I\to K$ maps the left half of $I$ onto the Hawaiian earring and the right half onto $I$.}
\label{fig:gamma-contraejemplo}
\end{figure}
\end{ejemplo}

\begin{figure}[htbp]
\centering
\tikzset{every picture/.style={line width=0.75pt}}

\begin{tikzpicture}[x=0.75pt,y=0.75pt,yscale=-1,xscale=1]

\draw[color=figTienda,line width=1.5] (354,151.56) -- (372,151.56);
\draw[color=figTienda,line width=1.5] (354,154.73) -- (372,154.73);
\draw[color=figTienda,line width=1.5] (371.81,151.57) .. controls (371.87,151.56) and (371.94,151.56) .. (372,151.56) .. controls (372.88,151.56) and (373.59,152.27) .. (373.59,153.14) .. controls (373.59,154.02) and (372.88,154.73) .. (372,154.73) .. controls (371.91,154.73) and (371.81,154.72) .. (371.72,154.71);

\draw[color=figPurple,line width=1.5] (85.94,151.58) -- (155.44,151.58);
\draw[color=figTienda,line width=1.5] (137.44,151.58) -- (155.44,151.58);
\draw[color=figGreen,line width=1.5] (85.94,151.58) -- (119.44,151.58);
\draw[color=figPurple,line width=1.5] (302.44,151.58) -- (354,151.56);

\draw[color=figGreen,line width=1.5] (252.44,151.58) .. controls (252.44,137.78) and (263.64,126.58) .. (277.44,126.58) .. controls (291.25,126.58) and (302.44,137.78) .. (302.44,151.58) .. controls (302.44,165.39) and (291.25,176.58) .. (277.44,176.58) .. controls (263.64,176.58) and (252.44,165.39) .. (252.44,151.58) -- cycle;
\draw[color=figGreen,line width=1.5] (274.17,151.58) .. controls (274.17,143.77) and (280.5,137.44) .. (288.31,137.44) .. controls (296.11,137.44) and (302.44,143.77) .. (302.44,151.58) .. controls (302.44,159.39) and (296.11,165.72) .. (288.31,165.72) .. controls (280.5,165.72) and (274.17,159.39) .. (274.17,151.58) -- cycle;
\draw[color=figGreen,line width=1.5] (288.31,151.58) .. controls (288.31,147.68) and (291.47,144.51) .. (295.37,144.51) .. controls (299.28,144.51) and (302.44,147.68) .. (302.44,151.58) .. controls (302.44,155.49) and (299.28,158.65) .. (295.37,158.65) .. controls (291.47,158.65) and (288.31,155.49) .. (288.31,151.58) -- cycle;

\draw[color=figDarkRed,fill=figRed] (300.36,151.58) .. controls (300.36,150.43) and (301.29,149.5) .. (302.44,149.5) .. controls (303.6,149.5) and (304.53,150.43) .. (304.53,151.58) .. controls (304.53,152.74) and (303.6,153.67) .. (302.44,153.67) .. controls (301.29,153.67) and (300.36,152.74) .. (300.36,151.58) -- cycle;
\draw[color=figDarkRed,fill=figRed] (83.86,151.58) .. controls (83.86,150.43) and (84.79,149.5) .. (85.94,149.5) .. controls (87.1,149.5) and (88.03,150.43) .. (88.03,151.58) .. controls (88.03,152.74) and (87.1,153.67) .. (85.94,153.67) .. controls (84.79,153.67) and (83.86,152.74) .. (83.86,151.58) -- cycle;
\draw[color=figGray,fill=figPurple] (153.36,151.58) .. controls (153.36,150.43) and (154.29,149.5) .. (155.44,149.5) .. controls (156.6,149.5) and (157.53,150.43) .. (157.53,151.58) .. controls (157.53,152.74) and (156.6,153.67) .. (155.44,153.67) .. controls (154.29,153.67) and (153.36,152.74) .. (153.36,151.58) -- cycle;

\draw[draw opacity=0,fill=figRed] (118.61,151.58) .. controls (118.61,150.43) and (119.54,149.5) .. (120.69,149.5) .. controls (121.85,149.5) and (122.78,150.43) .. (122.78,151.58) .. controls (122.78,152.74) and (121.85,153.67) .. (120.69,153.67) .. controls (119.54,153.67) and (118.61,152.74) .. (118.61,151.58) -- cycle;
\draw[draw opacity=0,fill=figRed] (103.27,151.58) .. controls (103.27,150.61) and (104.06,149.83) .. (105.02,149.83) .. controls (105.99,149.83) and (106.78,150.61) .. (106.78,151.58) .. controls (106.78,152.55) and (105.99,153.34) .. (105.02,153.34) .. controls (104.06,153.34) and (103.27,152.55) .. (103.27,151.58) -- cycle;
\draw[draw opacity=0,fill=figRed] (94.08,151.58) .. controls (94.08,150.84) and (94.69,150.23) .. (95.43,150.23) .. controls (96.18,150.23) and (96.78,150.84) .. (96.78,151.58) .. controls (96.78,152.33) and (96.18,152.93) .. (95.43,152.93) .. controls (94.69,152.93) and (94.08,152.33) .. (94.08,151.58) -- cycle;

\draw (158.33,118.42) .. controls (182.83,102.33) and (218.86,107.29) .. (244.45,117.77);
\draw[shift={(246,118.42)},rotate=203.04,color=black,line width=0.75] (10.93,-3.29) .. controls (6.95,-1.4) and (3.31,-0.3) .. (0,0) .. controls (3.31,0.3) and (6.95,1.4) .. (10.93,3.29);

\draw[draw opacity=0,fill=figTienda] (135.36,151.58) .. controls (135.36,150.43) and (136.29,149.5) .. (137.44,149.5) .. controls (138.6,149.5) and (139.53,150.43) .. (139.53,151.58) .. controls (139.53,152.74) and (138.6,153.67) .. (137.44,153.67) .. controls (136.29,153.67) and (135.36,152.74) .. (135.36,151.58) -- cycle;
\draw[draw opacity=0,fill=figTienda] (351.91,151.56) .. controls (351.91,150.41) and (352.85,149.47) .. (354,149.47) .. controls (355.15,149.47) and (356.09,150.41) .. (356.09,151.56) .. controls (356.09,152.71) and (355.15,153.64) .. (354,153.64) .. controls (352.85,153.64) and (351.91,152.71) .. (351.91,151.56) -- cycle;
\draw[color=figGray,fill=figPurple] (351.91,154.73) .. controls (351.91,153.58) and (352.85,152.64) .. (354,152.64) .. controls (355.15,152.64) and (356.09,153.58) .. (356.09,154.73) .. controls (356.09,155.88) and (355.15,156.82) .. (354,156.82) .. controls (352.85,156.82) and (351.91,155.88) .. (351.91,154.73) -- cycle;

\draw (289,149.58) node[anchor=north west,inner sep=0.75pt,font=\tiny,color=figGreen] {$...$};
\draw (320.1,121.89) node[anchor=north west,inner sep=0.75pt,color=black] {$K$};
\draw (192,88.4) node[anchor=north west,inner sep=0.75pt] {$\gamma$};
\node[anchor=north,inner sep=0.75pt,color=figTienda] at (146.44,130.58) {$J$};
\node[anchor=north east,inner sep=0.75pt,color=black] at (123.94,121.89) {$I$};

\end{tikzpicture}
\caption{The modified map $\gamma$, showing the outward and return traversal of $J$ defining the tent map.}
\label{fig:gamma2-contraejemplo}
\end{figure}
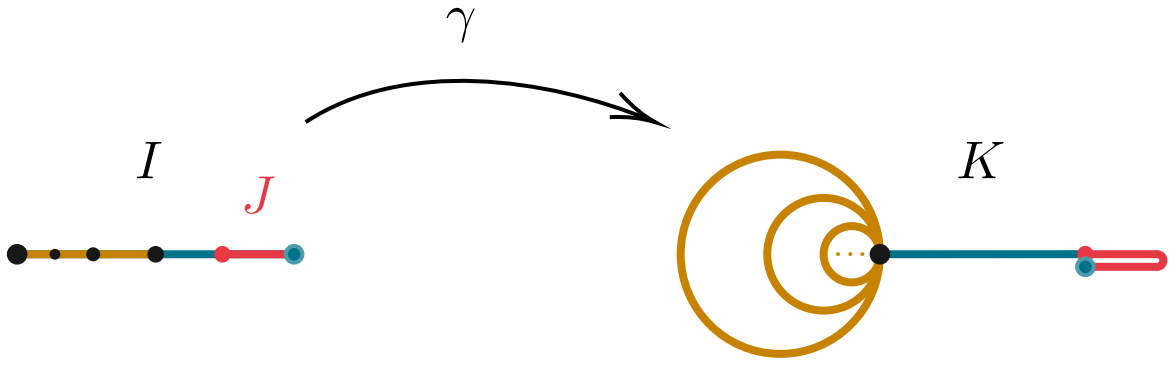

The previous example can be modified to achieve any desired topological entropy (even infinite). We only have to redefine the map in the right half of the segment in such a way that it stretches the third quarter of the interval covering the three first quarters and insert an appropriate rescaling of a surjective interval map of the desired entropy keeping $0$ fixed, in the fourth quarter (see \Cref{fig:gamma2-contraejemplo} for entropy $\log 2$).  

Thus the same space $K$, with the same embedding and cohomology, can be an attractor of continuous maps with any prescribed entropy. In particular, its non-finitely generated first Čech cohomology does not force positive entropy once we allow arbitrary continuous maps.

Although the main results of the paper do not hold for general continuous maps, taking into account that Manning's theorem holds also for maps of compact polyhedra (see \cite[Theorem~2]{Manning1975}) we actually have proved the following result.

\begin{teorema}
\label{thm:cota-manning-continua2}
Let $f\colon P\to P$ be a continuous map of a compact polyhedron and consider the inverse limit space $K=\varprojlim(P,f)$. Then $\check H^1(K;\Z)$ has finite rational rank $r_1$ and  finitely many denominators. Let $m_1$ denote the product of these denominators, taking $m_1=1$ if there are none. If $r_1>0$, then
\[
\htop(f)\geq\frac{\log m_1}{r_1}.
\]
\end{teorema}

Roughly speaking, this result says that to generate an inverse limit space of a compact polyhedron with a single bonding map with complicated algebraic topology, the dynamics of the map must exhibit a   complicated dynamical behaviour, i.e., must have positive entropy. This result may be of independent interest in connection with a classical result by Barge and Diamond \cite{BargeDiamond1994} (see also \cite{DARJI2017793}) that states that if a continuous map of a graph has positive topological entropy then the associated inverse limit space contains an indecomposable subcontinuum. Hence, in this setting, complicated dynamical behaviour generates a complicated topological structure in the limit. Moreover, combining both results we obtain the following result.

\begin{corolario}\label{cor:continuum}
    Let $f\colon \Gamma\to \Gamma$ be a continuous map of a finite graph and consider the inverse limit space $K=\varprojlim(\Gamma,f)$. Suppose that $\check H^1(K;\Z)$ is not finitely generated. Then $K$ contains an indecomposable continuum.
\end{corolario}

We point out that the converse of this result does not hold since the Knaster continuum is an indecomposable continuum that is the inverse limit of the full tent map of the interval but its first integral \v Cech cohomology group is zero.

\subsection*{Declaration about the use of AI}
The authors made use of Claude (Anthropic) as an additional reader during the final stage of preparation of the paper. It pointed out some minor errors and gaps that were subsequently corrected by the authors and helped locate the preprint \cite{Maloney2016}. It also suggested the formulation of \Cref{cor:continuum} as a combination of \Cref{thm:cota-manning-continua2} with the result of Barge and Diamond. All suggestions were independently checked and, where adopted, rewritten by the authors, who take full responsibility for the content of the publication.

\bibliographystyle{plain}
\bibliography{referenciaspaper}

\end{document}